\documentclass[11pt]{article}
\usepackage{amsmath,amssymb,amsfonts,amsthm}
\usepackage[totalwidth=17cm,totalheight=24cm]{geometry}
\usepackage{float}
\usepackage[
  colorlinks=true,
  allcolors=blue,
  linktoc=all,
  bookmarksopen=true,
  bookmarksnumbered=true
]{hyperref}
\hypersetup{
  pdftitle={Twisted Dirac Zero Modes on T*CP2 and on the Canonical Bundle of the Flag Manifold},
  pdfauthor={Kirill Krasnov}
}

\newcommand{\CP}{\mathbb{CP}}
\newcommand{\C}{\mathbb C}
\newcommand{\Z}{\mathbb Z}

\newcommand{\Hq}{\mathbb H}

\newcommand{\im}{{\rm i}\,}
\newcommand{\tz}{\tilde z}
\newcommand{\tw}{\tilde w}

\newtheorem{lemma}{Lemma}[section]
  \newtheorem{proposition}[lemma]{Proposition} 
    \newtheorem{theorem}[lemma]{Theorem}
   \newtheorem{corollary}[lemma]{Corollary}
   \theoremstyle{remark}\newtheorem{remark}[lemma]{Remark}

\title{Twisted Dirac Zero Modes on $T^*\CP^2$ and on the Canonical
Bundle of the Flag Manifold}
\author{Kirill Krasnov\\
School of Mathematical Sciences, University of Nottingham, NG7 2RD, UK}
\date{}

\begin{document}

\maketitle

\begin{abstract}
We determine the complete square-integrable kernels of the naturally
twisted Dirac operators on two complete eight-manifolds of special
holonomy with isometry group ${\rm U}(3)$: the cotangent bundle
$T^*\CP^2$ with Calabi's hyper-K\"ahler metric, and the canonical
bundle of the flag manifold $F_{1,2}={\rm SU}(3)/T^2$ with Calabi's
Ricci-flat metric.  In both cases the kernel is chiral, and we give it
explicitly, with radial profiles, as a sum of irreducible
representations of ${\rm SU}(3)$.  The proofs combine an equivariant separation of variables with a
completeness argument, based on weighted squares of the Dirac operator,
showing that the separated families exhaust the $L^2$ kernel.  On
$T^*\CP^2$ the hyper-K\"ahler structure enters twice: the parallel
spinors remove three of the eight spinor components, and the exactness
of the holomorphic symplectic form makes every zero mode a singlet of
the ${\rm Sp}(1)$ generated by the K\"ahler forms, which excludes
negative chirality.  We also interpret both zero mode spectra as cohomology groups of the zero section.
\end{abstract}

\setcounter{tocdepth}{2}
\tableofcontents

\section{Introduction}
\label{sec:intro}

\subsection{Twisted Dirac operators on special-holonomy manifolds}
\label{sec:intro-math}

On a compact manifold the index theorem gives the difference of the
dimensions of the two chiral parts of the kernel of a Dirac operator,
and vanishing theorems often give more.  On a complete non-compact
manifold one first has to specify an analytic condition, and the
natural one is square integrability.  The $L^2$ kernel then depends
on the asymptotic geometry, on the behaviour at the special orbits and
on the connection used to twist the operator, and not only on the
topology, so it has to be computed.  When the manifold has a large
isometry group the kernel is a representation of that group, and its
decomposition into irreducible representations carries much more
information than its dimension.

Manifolds of special holonomy are a natural setting for this problem.
They carry parallel spinors and distinguished harmonic two-forms, and a
harmonic two-form with integral periods can be used as the curvature of
a line-bundle connection.  The twisted Dirac operator can then have
$L^2$ zero modes even when the untwisted one has none.  The
four-dimensional prototype is the Eguchi--Hanson space
\cite{EguchiHanson:1978}, which is both the canonical bundle
$K_{\CP^1}$ and the cotangent bundle $T^*\CP^1$, twisted by the
connection whose curvature is the $L^2$ harmonic two-form.  Its
spectrum was found in \cite{Franchetti:2018,FranchettiKrasnov:2023}; see
also \cite{Pope:1978zx,Jante:2013kha}.  For twisting degree
$\mathcal N\geq0$ on the bolt,
\begin{equation}
 \ker_{L^2}D_{\mathcal N}\cong
 \bigoplus_{d=0}^{\lfloor(\mathcal N-2)/2\rfloor}
 V_{\mathcal N-2-2d},
 \qquad
 \dim\ker_{L^2}D_{\mathcal N}
 =\Bigl\lfloor\frac{\mathcal N^2}{4}\Bigr\rfloor,
 \label{eq:intro-EH-representations}
\end{equation}
where $V_k$ is the ${\rm SU}(2)$ representation of dimension $k+1$.

In eight dimensions Calabi's two constructions, Ricci-flat K\"ahler
metrics on canonical bundles and hyper-K\"ahler metrics on cotangent
bundles \cite{Calabi:1979}, give distinct spaces.  In the companion
paper \cite{KrasnovCP1CP2} we solved the problem on the canonical bundle
of $\CP^1\times\CP^2$, for every equivariant line bundle.  There every
$L^2$ zero mode is a Dolbeault cohomology class on the zero section,
realised once when a condition at infinity holds, and we conjectured
that the same description holds for the canonical bundle of every
compact homogeneous K\"ahler--Einstein manifold
\cite[Conjecture~1.3]{KrasnovCP1CP2}.  In the present paper we solve the
problem for the natural twists on two further eight-manifolds: the
canonical bundle of the flag manifold, which further tests this conjecture on a base that is not a product of projective spaces, and the cotangent
bundle $T^*\CP^2$, which is of the other kind.

\subsection{The geometries and their natural twists}
\label{sec:intro-geometries}

\begin{table}[H]
\centering
\small
\renewcommand{\arraystretch}{1.15}
\begin{tabular}{c|c|c|c|c}
principal orbit & isometry group & special orbit & complete space
  & holonomy \\ \hline
$S^7$ & $\operatorname{SO}(5)\times\operatorname{SO}(3)$
  & $S^4$ & $\mathbb R^4\ltimes S^4$ & $\operatorname{Spin}(7)$ \\
$S^7/\mathbb Z_4$ & $\operatorname{U}(4)$
  & $\CP^3$ & $K_{\CP^3}$ & $\operatorname{SU}(4)$ \\
$N^{1,1}$ & $\operatorname{U}(3)$
  & $F_{1,2}$ & $K_{F_{1,2}}$ & $\operatorname{SU}(4)$ \\
$M^{2,3}$ & $\operatorname{SU}(3)\times\operatorname{U}(2)$
  & $S^2\times\CP^2$ & $K_{S^2\times\CP^2}$
  & $\operatorname{SU}(4)$ \\
$Q^{1,1,1}$ & $\operatorname{SU}(2)^3\times\operatorname{U}(1)$
  & $(S^2)^3$ & $K_{(S^2)^3}$ & $\operatorname{SU}(4)$ \\
$Q^{1,1,1}$ & $\operatorname{SU}(2)^3\times\operatorname{U}(1)$
  & $(S^2)^2$ & $\mathbb C^2\ltimes(S^2)^2$
  & $\operatorname{SU}(4)$ \\
$V^{5,2}$ & $\operatorname{SO}(5)\times\operatorname{U}(1)$
  & $S^4$ & $T^*S^4$ & $\operatorname{SU}(4)$ \\
$N^{1,1}$ & $\operatorname{U}(3)$
  & $\CP^2$ & $T^*\CP^2$ & $\operatorname{Sp}(2)$
\end{tabular}
\caption{A selection of complete cohomogeneity-one Ricci-flat
eight-manifolds of special holonomy, adapted from
\cite{Cvetic:2001zb}.  This paper treats the two $N^{1,1}$ entries; the
$M^{2,3}$ entry is treated in \cite{KrasnovCP1CP2}.  Here
$\mathbb R^4\ltimes S^4$ and $\mathbb C^2\ltimes(S^2)^2$ denote the
corresponding vector bundles.}
\label{tab:intro-eight-dimensional-zoo}
\end{table}

Complete irreducible eight-manifolds with parallel spinors have
holonomy ${\rm Spin}(7)$, ${\rm SU}(4)$ or ${\rm Sp}(2)$.
Table~\ref{tab:intro-eight-dimensional-zoo} lists the explicit
cohomogeneity-one examples collected in \cite{Cvetic:2001zb}.  The two
spaces of this paper,
\begin{equation}
 T^*\CP^2\quad\text{(holonomy ${\rm Sp}(2)$)},
 \qquad
 K_{F_{1,2}}\quad\text{(holonomy ${\rm SU}(4)$)},
 \label{eq:intro-two-spaces}
\end{equation}
have the same principal orbit, the Aloff--Wallach space
$N^{1,1}={\rm SU}(3)/{\rm U}(1)$, and the same isometry group
${\rm U}(3)$, but different special orbits, $\CP^2$ and
$F_{1,2}={\rm SU}(3)/T^2$, and different holonomy.  They allow a
comparison between the hyper-K\"ahler and the Calabi--Yau case with
the same symmetry.

\paragraph{The flag manifold.}
On the canonical bundle there is, up to normalisation, a unique
invariant ${\rm U}(1)$ connection whose curvature is an $L^2$ harmonic
two-form.  It is the direct analogue of the Eguchi--Hanson twist, and
its restriction to the zero section represents $c_1(F_{1,2})$, so the
twisting bundle restricts to a power $K_{F_{1,2}}^n$ of the canonical
bundle.  Since $K_{F_{1,2}}=\mathcal O(-2,-2)$ has a square root,
$n\in\tfrac12\Z$.

\paragraph{The cotangent bundle.}
On $T^*\CP^2$ there is no $L^2$ harmonic two-form.  The natural twist
is instead the connection on the circle bundle of the hyper-K\"ahler
quotient construction of the metric.  Its curvature is harmonic,
smooth at the bolt and of type $(1,1)$ for every complex structure in
the hyper-K\"ahler family, and it decays as $r^{-2}$ without being
square integrable.  The twisting bundle restricts to $\mathcal O(-2n)$
on the zero section, so $n\in\tfrac12\Z$, and since
$H^2(T^*\CP^2;\Z)\cong\Z$ these are all the line bundles on
$T^*\CP^2$.

\subsection{Results}
\label{sec:intro-results}

We write $V_{(p,q)}$ for the ${\rm SU}(3)$ representation of highest
weight $(p,q)$, so that $V_{(1,0)}=\mathbf3$ and
$\dim V_{(p,q)}=\tfrac12(p+1)(q+1)(p+q+2)$, and $D^{(n)}_\pm$ for the
two chiral parts of the Dirac operator twisted with charge $n$.  In
both cases the negative-chirality $L^2$ kernel vanishes, and the
positive-chirality kernel lies in two spinor components, called $z_3$
and $\tilde z_3$ in the main text, which carry the modes of positive
and of negative charge.

\begin{theorem}[$T^*\CP^2$; Theorem~\ref{tcp:thm:main}]\label{thm:intro-tcp2}
For the hyper-K\"ahler Calabi metric and the natural twist,
$\ker_{L^2}D_-^{(n)}=0$ for every $n\in\tfrac12\Z$, and
\begin{equation}\label{eq:intro-tcp2-kernel}
 \ker_{L^2}D_+^{(n)}\cong
 \begin{cases}
 \displaystyle\bigoplus_{\substack{p,q\geq0\\p+2q=2n-3}}
       V_{(p,q)},&n\geq\dfrac32,\\[5mm]
 0,&|n|<\dfrac32,\\[3mm]
 \displaystyle\bigoplus_{\substack{p,q\geq0\\2p+q=-2n-3}}
       V_{(p,q)},&n\leq-\dfrac32.
 \end{cases}
\end{equation}
Consequently
$\dim\ker_{L^2}D_+^{(n)}=n^2(n^2-1)/4$ for integral $|n|\geq2$ and
$\tfrac14(n^2-\tfrac14)^2$ for half-integral $|n|\geq\tfrac32$.
\end{theorem}

The first spectra of positive charge are
\begin{equation}
\begin{array}{c|ccccc}
n&\tfrac32&2&\tfrac52&3&\tfrac72\\ \hline
\ker_{L^2}D_+^{(n)}&
V_{(0,0)}&V_{(1,0)}&V_{(2,0)}\oplus V_{(0,1)}&
V_{(3,0)}\oplus V_{(1,1)}&V_{(4,0)}\oplus V_{(2,1)}\oplus V_{(0,2)}
\end{array}
\label{eq:intro-tcp2-table}
\end{equation}
There is a gap, $|n|<\tfrac32$, and at $n=2$ the kernel is a single
fundamental representation.  The radial profiles are elementary; for
instance the mode in $V_{(p,q)}$ is
$z_3\propto(r^2-\ell^2)^{q/2}r^{-1}(r^2+\ell^2)^{-(p+q+4)/2}$ times a
highest-weight matrix coefficient.

\begin{theorem}[$K_{F_{1,2}}$; Theorem~\ref{main:thm:flag}]\label{thm:intro-flag}
For the Calabi metric and the twist with $L^2$ harmonic curvature,
$\ker_{L^2}D_-^{(n)}=0$ for every $n\in\tfrac12\Z$, and
\begin{equation}\label{eq:intro-flag-kernel}
 \ker_{L^2}D_+^{(n)}\cong
 \bigoplus_{\substack{0\leq j<|n|\\j-|n|\in\Z}}
       V_{(2j,2j)},
 \qquad
 \dim\ker_{L^2}D_+^{(n)}=
 \begin{cases}
 n^2(2n^2-1),&n\in\Z,\\[1mm]
 2(n^2-\tfrac14)^2,&n\in\Z+\tfrac12.
 \end{cases}
\end{equation}
\end{theorem}

The first mode is a singlet at $|n|=1$, there are no modes at
$|n|=\tfrac12$, and the adjoint representation appears at
$|n|=\tfrac32$.  The flag spectrum has the same pattern of degrees as
the Eguchi--Hanson spectrum \eqref{eq:intro-EH-representations}, now in
representations of ${\rm SU}(3)$.

\subsection{Method}
\label{sec:intro-method}

The principal orbits are homogeneous spaces $G/H$ with non-trivial
continuous isotropy, and we describe spinors on them equivariantly.  Let
$\rho:H\to{\rm GL}(S)$ be the lift to the spinor module of the isotropy
representation, and $\chi:H\to{\rm U}(1)$ the character of the
homogeneous twisting line bundle.  Sections of the twisted spinor bundle
$G\times_H(S\otimes\C_\chi)$ are functions $\Psi:G\to S$ with
\begin{equation}
 \Psi(gh)=\rho(h)^{-1}\chi(h)^{-1}\Psi(g),
 \qquad
 R_X\Psi=-\bigl(\rho_*(X)+\chi_*(X)\bigr)\Psi
 \quad (X\in\mathfrak h).
 \label{eq:intro-finite-equivariance}
\end{equation}
This is the standard homogeneous-bundle method
\cite{CamporesiHiguchi:1996,Dolan:2003}.  The horizontal part of the
Dirac operator is expressed through root operators of
$\mathfrak{su}(3)$, while the equivariance conditions fix the weights.
The twisting charge enters twice: it shifts the equivariance weights,
and it modifies the radial part of the operator.

Each chiral equation then becomes a matrix of radial operators and root
operators acting on eight component functions.  Requiring each
component to be annihilated separately by its radial operator and by
the relevant root operators gives the \emph{separated extremal-weight
ansatz}.  Its solutions are extremal-weight vectors with explicit radial
profiles, and a two-sided radial test decides square integrability at
the bolt and at infinity.

The main analytic task is to prove that the separated families exhaust
the $L^2$ kernel, i.e.\ that no cancellations between components produce
further zero modes.  The mechanism is the one used for Eguchi--Hanson and
for $K_{\CP^1\times\CP^2}$ in \cite{KrasnovCP1CP2}: one squares the Dirac
operator, adds a multiple of the first-order equation chosen to cancel
the couplings to the extremal components, and integrates by parts with
respect to a modified radial measure, obtaining a sum of non-negative
terms.
\begin{itemize}
\item On $K_{F_{1,2}}$ the radial geometry is that of every Calabi
  canonical bundle of complex dimension four, and the two-stage argument
  of \cite[Sections~4.3--4.4]{KrasnovCP1CP2} applies.  In each $L_7$
  eigenspace one component is singled out by its radial operator.  One
  form of the square couples the other three only among themselves,
  which isolates the distinguished component; the other form couples
  only the distinguished component to the rest, and these couplings
  then vanish.  This separates the radial and angular equations.  The
  angular operators of the flag manifold couple three components, and
  their kernel is excluded by completing squares and using the
  equivariance weights.
\item On $T^*\CP^2$ the hyper-K\"ahler structure does part of the work.
  The twisting curvature takes values in $\mathfrak{sp}(2)$, so it
  annihilates the three parallel spinors, and a Bochner argument shows
  that every zero mode is orthogonal to them.  This removes three of the
  eight components.  The remaining five are controlled by a weighted
  square with a positive semidefinite radial weight.  One entry of the
  weight grows like $r^4$, and removing the cutoffs requires an extra
  decay estimate for one component, which follows from a gap in the
  indicial roots of its equation.  Negative chirality is excluded by a
  separate argument (Theorem~\ref{tcp:thm:sp1-invariance}).  The three
  K\"ahler forms act on spinors by Clifford multiplication as
  $\mathfrak{sp}(1)$, and negative-chirality spinors contain no
  singlets.  Using the exactness of the holomorphic symplectic form, with
  a primitive of linear growth obtained from the quotient construction
  \cite{HitchinKLR:1987}, we show that every $L^2$ zero mode is a
  singlet.  This argument applies to any complete hyper-K\"ahler
  manifold with an exact holomorphic symplectic form whose primitive
  grows at most linearly, twisted by a connection with curvature in
  $\mathfrak{sp}(2)$.
\end{itemize}

\subsection{An interpretation: cohomology of the zero section}
\label{sec:intro-Dolbeault-spectra}

The spectra of Theorems~\ref{thm:intro-tcp2} and~\ref{thm:intro-flag}
have a simple description in terms of holomorphic geometry on the zero
section.  It is not used in the proofs, which are direct computations
with the twisted Dirac operator.

\paragraph{Spinors as forms.}
Both manifolds are Ricci-flat K\"ahler, so their canonical bundles are
trivial, the spinor bundle can be identified with $\Lambda^{0,*}$, and
the Dirac operator twisted by a holomorphic line bundle $L$ becomes
$\sqrt2(\bar\partial_L+\bar\partial_L^{\,*})$ on $L$-valued
$(0,q)$-forms.  The two chiralities are the even and odd form degrees;
which is which depends on the complex orientation, and differs between
the two examples (Appendix~\ref{tcp:subsec:dolbeault-component-dictionary}).
For positive charge all $L^2$ zero modes lie in the single component
$z_3$, which is a \emph{horizontal} $(0,r)$-form, $r$ being the complex
dimension of the zero section
(Appendix~\ref{tcp:subsec:dolbeault-component-dictionary} and
\cite[Section~3.7]{KrasnovCP1CP2}).

\paragraph{The zero section and its normal bundle.}
Each manifold is the total space of a holomorphic vector bundle $E\to B$
over its zero section, $E=T^*\CP^2$ over $B=\CP^2$, and $E=K_B$ over
$B=F_{1,2}$.  The normal bundle of the zero section is $E$, and near
$B$ a holomorphic object can be expanded in powers of the fibre
coordinates.  The coefficient of fibre degree $d$ of a horizontal
$(0,r)$-form with values in $L$ is a $(0,r)$-form on $B$ with values in
$L|_B\otimes{\rm Sym}^dE^*$, and a mode of fibre degree $d$ vanishes to
order $d$ at the bolt.  This is visible in the explicit solutions: on
$T^*\CP^2$ the mode in $V_{(p,q)}$ has the factor $(r^2-\ell^2)^{q/2}$,
which vanishes as $\rho^q$ in the distance $\rho$ from the bolt, so its
fibre degree is $q$; on $K_{F_{1,2}}$ the mode in $V_{(2j,2j)}$ vanishes
as $\rho^{|n|-j-1}$ (Theorem~\ref{main:thm:flag}).

\paragraph{Serre duality.}
For a holomorphic vector bundle $F$ on a compact complex manifold $X$ of
dimension $r$, $H^r(X,F)\cong H^0(X,K_X\otimes F^*)^*$
\cite{Wells:2008}, and the isomorphism is equivariant.  Applied to the
zero section, one finds in both cases, for positive charge,
\begin{equation}
 \ker_{L^2}D_+^{(n)}\cong
 \bigoplus_{d\geq0}H^{r}\bigl(B,L_n|_B\otimes{\rm Sym}^dE^*\bigr)
 \cong
 \bigoplus_{d\geq0}
 H^0\bigl(B,K_B\otimes L_n|_B^{-1}\otimes{\rm Sym}^dE\bigr)^*.
 \label{eq:intro-Dolbeault-formula}
\end{equation}
The negative-charge kernels are obtained by charge conjugation.  The
sum is finite because $E$ is a negative bundle.  On $\CP^a$, the
sections of $\mathcal O(k)$, $k\geq0$, are the homogeneous polynomials
of degree $k$ in $a+1$ variables, and $K_{\CP^a}=\mathcal O(-a-1)$.
With the convention $\nabla+\im A_n$, positive charge corresponds to
negative line bundles on the zero section.

\paragraph{The case of $T^*\CP^2$.}
Here $E$ is the holomorphic cotangent bundle $\Omega^1$ of $\CP^2$.  Its
fibre coordinates are the coefficients of $dz_1,dz_2$ in a holomorphic
one-form, so a polynomial of degree $q$ in them is a section of
${\rm Sym}^q(\Omega^1)^*$, while its Serre dual involves
${\rm Sym}^q\Omega^1$.  With $K_{\CP^2}=\mathcal O(-3)$ and
$L_n|_{\CP^2}=\mathcal O(-2n)$, the summand of fibre degree $q$ is
\begin{equation}
 H^0\bigl(\CP^2,{\rm Sym}^q\Omega^1\otimes\mathcal O(2n-3)\bigr)^*.
 \label{eq:intro-tcp-Dolbeault}
\end{equation}
At $q=0$ this is the dual of the space of homogeneous polynomials of
degree $2n-3$, which explains the threshold $n=\tfrac32$ (the $3$ comes
from $K_{\CP^2}=\mathcal O(-3)$) and the fundamental representation at
$n=2$.  For general $q$ the space is non-zero precisely when
$p=2n-3-2q\geq0$, and it carries $V_{(p,q)}$.  This reproduces
\eqref{eq:intro-tcp2-kernel}.

\paragraph{The flag manifold.}
Realise $F_{1,2}$ as the incidence hypersurface
$\{(Z,W)\in\CP^2\times(\CP^2)^*:W(Z)=0\}$, and let $\mathcal O(a,b)$ be
the restrictions of the product line bundles.  Adjunction gives
$K_{F_{1,2}}=\mathcal O(-2,-2)$, and $L_n|_B=\mathcal O(-2n,-2n)$.  The
summand of fibre degree $d$ is then $H^0(F_{1,2},\mathcal O(k,k))^*$
with $k=2n-2d-2$, which by the Borel--Weil theorem \cite{Brion:2004} is
the representation $V_{(k,k)}$.  This reproduces
\eqref{eq:intro-flag-kernel}.  It is also what
\cite[Conjecture~1.3]{KrasnovCP1CP2} predicts: the bundles
$\mathcal O(a,a)$ on $F_{1,2}$ have cohomology only in degree $0$
($a\geq0$) or $3$ ($a\leq-2$), and none for $a=-1$, which is the
absence of modes at $|n|=\tfrac12$ and of negative chirality.

\paragraph{What the formula does not say.}
Formula \eqref{eq:intro-Dolbeault-formula} presupposes the outcome of
the analysis, namely that the $L^2$ zero modes sit in the horizontal
top-degree component.  Holomorphic geometry alone does not decide this: for the general
twists of $K_{\CP^1\times\CP^2}$, for instance, the condition at
infinity removes some holomorphically allowed classes
\cite{KrasnovCP1CP2}.  It is the analysis that decides which classes
are realised by normalisable zero modes.  Note also that $T^*\CP^2$ is not a canonical bundle, so the
conjecture of \cite{KrasnovCP1CP2} does not apply to it; formula
\eqref{eq:intro-tcp-Dolbeault} is its analogue with $K_B$ replaced by
$T^*B$.

\subsection{Organisation of the paper}
\label{sec:intro-organisation}

Sections~\ref{tcp:sec:geometry} and~\ref{tcp:sec:dirac-zero-modes}
treat $T^*\CP^2$. Section~\ref{tcp:sec:geometry} derives the hyper-K\"ahler metric from
the quotient construction, its natural twist and the twisted Dirac
operator.  Section~\ref{tcp:sec:dirac-zero-modes} states the main theorem
for $T^*\CP^2$, writes the chiral equations, removes the
parallel-spinor directions, proves term-by-term vanishing on the
remaining five components, and solves the separated equations.
Sections~\ref{main:sec:flag-calabi}
and~\ref{main:sec:flag-positive-chirality} treat $K_{F_{1,2}}$ in the
same order; there we use the general Calabi construction of
\cite[Section~2]{KrasnovCP1CP2} and describe only what is specific to
the flag manifold.  Section~\ref{main:sec:flag-positive-chirality}
separates the radial and angular equations for both chiralities,
determines the angular kernel, and solves the separated equations.  Appendices~\ref{app:sec:clifford}
and~\ref{app:sec:su3} collect the Clifford and ${\rm SU}(3)$
conventions.  Appendix~\ref{tcp:app:hk} proves the vanishing of the
negative-chirality kernel on $T^*\CP^2$ and describes the spinor
components there as $(0,q)$-forms.

\section{The Calabi metric on $T^*\CP^2$ and its twisted Dirac operator}
\label{tcp:sec:geometry}

Calabi's metric on $T^*\CP^2$ is most easily obtained as a
hyper-K\"ahler quotient of $\Hq^3$ by a circle.  The quotient gives at
once everything we need: the metric, a K\"ahler form, and a natural
twisting connection, namely the connection on the quotienting circle
bundle.  The metric has an isometric ${\rm SU}(3)$ action with
cohomogeneity one, so all these objects can be written in terms of a
radial coordinate and right-invariant one-forms on ${\rm SU}(3)$,
whose conventions are collected in Appendix~\ref{app:sec:su3}.
Section~\ref{tcp:sec:dirac-zero-modes} uses the orthonormal co-frame
and spin connection, through the Dirac operator, and the twist and
its curvature, through the quantisation condition and the parallel
spinors.  The section ends with the radial operator to which all
separated equations reduce.

\subsection{The metric from the hyper-K\"ahler quotient}
\label{tcp:subsec:metric}

Consider three quaternions, written as $2\times2$ complex matrices,
\begin{equation}
q_1 = \begin{pmatrix}W_1 & W_4 \\ -\bar W_4 & \bar W_1 \end{pmatrix},
\qquad
q_2 = \begin{pmatrix}W_2 & W_5 \\ -\bar W_5 & \bar W_2 \end{pmatrix},
\qquad
q_3 = \begin{pmatrix}W_3 & W_6 \\ -\bar W_6 & \bar W_3 \end{pmatrix},
\end{equation}
so that the unit imaginary quaternion is
${\bf i}={\rm diag}(\im,-\im)$.  The circle acts on the right,
$q_i\mapsto q_ie^{{\bf i}t}$, i.e.
\begin{equation}
(W_1,W_2,W_3,W_4,W_5,W_6)\mapsto
(e^{\im t}W_1,e^{\im t}W_2,e^{\im t}W_3,
 e^{-\im t}W_4,e^{-\im t}W_5,e^{-\im t}W_6).
\end{equation}
This action is tri-Hamiltonian.  The level set
$\sum_iq_i{\bf i}q_i^\dagger=\ell^2{\bf i}$ of the tri-moment map is
\begin{equation}\label{tcp:level-surface}
|W_1|^2+|W_2|^2+|W_3|^2-|W_4|^2-|W_5|^2-|W_6|^2=\ell^2,
\qquad
W_1W_4+W_2W_5+W_3W_6=0 .
\end{equation}
It is parametrised by $g\in{\rm SU}(3)$ and two positive numbers $a,b$:
\begin{equation}
(W_1,W_2,W_3)=a\,(1,0,0)\,g,
\qquad
(W_4,W_5,W_6)=b\,(0,1,0)\,\bar g .
\end{equation}
The second equation in \eqref{tcp:level-surface} then holds
identically, and the first becomes $a^2-b^2=\ell^2$.  With the radial
coordinate $r^2=a^2+b^2$,
\begin{equation}
a^2=\tfrac12(r^2+\ell^2),
\qquad
b^2=\tfrac12(r^2-\ell^2).
\end{equation}
This parametrisation is one-to-one where $b>0$: the rows
$(W_1,W_2,W_3)/a$ and $\overline{(W_4,W_5,W_6)}/b$ are orthonormal by
the second equation in \eqref{tcp:level-surface}, and the third row of
$g$ is then fixed by $\det g=1$.  The quotienting circle acts by
$g\mapsto{\rm diag}(e^{\im t},e^{\im t},e^{-2\im t})\,g$, and the
isometric ${\rm SU}(3)$ acts by right multiplication of $g$.

Let $Y=dg\,g^{-1}$ be the right-invariant Maurer--Cartan form,
parametrised as in \eqref{Y}:
\begin{equation}\label{tcp:Y}
Y=\begin{pmatrix}
\im\alpha_1 & \nu & \mu\\
-\bar\nu & \im\alpha_2 & \Sigma\\
-\bar\mu & -\bar\Sigma & -\im(\alpha_1+\alpha_2)
\end{pmatrix},
\qquad
Q=\alpha_1+\alpha_2,\quad \lambda=\alpha_1-\alpha_2 .
\end{equation}
Since $\sum_i|dg_{1i}|^2=\alpha_1^2+|\nu|^2+|\mu|^2$,
$\sum_i|dg_{2i}|^2=\alpha_2^2+|\nu|^2+|\Sigma|^2$, and
$a\,da=b\,db=\frac r2dr$ gives $da^2+db^2=dr^2/(1-\ell^4/r^4)$, the
flat metric of $\C^6$ restricted to the level set is
\begin{equation}\label{tcp:metric-bundle}
\sum_{I=1}^6|dW_I|^2
=\frac{dr^2}{1-\ell^4/r^4}+a^2|\mu|^2+b^2|\Sigma|^2+r^2|\nu|^2
 +a^2\alpha_1^2+b^2\alpha_2^2 ,
\end{equation}
and the last two terms combine as
\begin{equation}\label{tcp:last-terms}
a^2\alpha_1^2+b^2\alpha_2^2
=\frac{r^2}4\Bigl(Q+\frac{\ell^2}{r^2}\lambda\Bigr)^2
 +\frac{r^2}4\Bigl(1-\frac{\ell^4}{r^4}\Bigr)\lambda^2 .
\end{equation}
The first term is the part along the orbits of the quotienting circle.
Removing it gives the hyper-K\"ahler metric on $T^*\CP^2$
\cite{Calabi:1979,Cvetic:2001zb},
\begin{equation}\label{tcp:metric}
ds^2=\frac{dr^2}{1-\ell^4/r^4}
+\frac12(r^2+\ell^2)|\mu|^2
+\frac12(r^2-\ell^2)|\Sigma|^2
+r^2|\nu|^2
+\frac{r^2}4\Bigl(1-\frac{\ell^4}{r^4}\Bigr)\lambda^2 ,
\qquad r\geq\ell .
\end{equation}
The principal orbits $r>\ell$ are copies of the Aloff--Wallach space
$N^{1,1}={\rm SU}(3)/{\rm U}(1)$, the ${\rm U}(1)$ being generated by
$Q$.  At $r=\ell$ the $\Sigma$ and $\lambda$ directions collapse, and
the special orbit is the zero section $\CP^2={\rm SU}(3)/{\rm U}(2)$,
the bolt.

We use the orthonormal co-frame
\begin{equation}\label{tcp:coframe}
e^8=h\,dr,\quad
e^{1,2}=a\,\mu_{1,2},\quad
e^{3,4}=b\,\Sigma_{1,2},\quad
e^{5,6}=r\,\nu_{1,2},\quad
e^7=d\,\lambda ,
\end{equation}
with $a,b$ as above and
\begin{equation}
h^2=\Bigl(1-\frac{\ell^4}{r^4}\Bigr)^{-1},\qquad
d^2=\frac{r^2}4\Bigl(1-\frac{\ell^4}{r^4}\Bigr),\qquad
ab=\frac12\sqrt{r^4-\ell^4},\qquad d=\frac{ab}r,\qquad
h^{-1}=\frac{2ab}{r^2}.
\end{equation}

\subsection{A K\"ahler form}
\label{tcp:sec:kahler-form}

The K\"ahler form on $\C^6$ for the complex structure in which the
$W_I$ are holomorphic is
$J_{\C^6}=\tfrac\im2\sum_IdW_I\wedge d\bar W_I$.  It is invariant
under the circle, and its contraction with the generating vector field
is the differential of the real moment map.  Its restriction to the
level set is therefore basic, and it descends to the quotient without
correction.  Writing $\mu=\mu_1+\im\mu_2$, and similarly for $\nu$ and
$\Sigma$, the two triples contribute
\begin{equation}\label{tcp:kahler-triples}
a\,da\wedge\alpha_1+a^2(\mu_1\wedge\mu_2+\nu_1\wedge\nu_2)
\quad\text{and}\quad
-b\,db\wedge\alpha_2+b^2(\nu_1\wedge\nu_2-\Sigma_1\wedge\Sigma_2),
\end{equation}
the complex conjugation of $g$ in the second triple reversing the
orientation of the $\Sigma$ plane.  Since $a\,da=b\,db=\tfrac r2dr$,
\begin{equation}\label{tcp:J1-invariant}
J_1=\frac r2\,dr\wedge\lambda
+a^2\mu_1\wedge\mu_2
-b^2\Sigma_1\wedge\Sigma_2
+r^2\nu_1\wedge\nu_2 .
\end{equation}
In the orthonormal co-frame \eqref{tcp:coframe},
\begin{equation}\label{tcp:J1-orthonormal}
J_1=e^{87}+e^{12}-e^{34}+e^{56},
\end{equation}
so the relative sign in the $(e^3,e^4)$ plane is fixed by the
quotient construction.  With the Maurer--Cartan equations
\begin{equation}\label{tcp:dQ-dlambda}
dQ=2\mu_1\wedge\mu_2+2\Sigma_1\wedge\Sigma_2,
\qquad
d\lambda=4\nu_1\wedge\nu_2+2\mu_1\wedge\mu_2-2\Sigma_1\wedge\Sigma_2,
\end{equation}
one checks directly that $J_1$ is exact,
\begin{equation}\label{tcp:J1-potential}
J_1=dA_J,
\qquad
A_J=\frac14\bigl(r^2\lambda+\ell^2Q\bigr).
\end{equation}

\subsection{Spin connection}
\label{tcp:subsec:spin-connection}

The Levi-Civita connection in the co-frame \eqref{tcp:coframe} is
needed only through the Dirac operator.  Its components along $Q$,
the generator of the isotropy, will produce the equivariance condition
of Section~\ref{tcp:subsec:dirac}.  Write
\begin{equation}
\begin{aligned}
\alpha&=\frac{a'}{ah}=\frac{r}{r^2+\ell^2}\sqrt{1-\frac{\ell^4}{r^4}},&
\beta&=\frac{b'}{bh}=\frac{r}{r^2-\ell^2}\sqrt{1-\frac{\ell^4}{r^4}},\\
\gamma&=\frac{1}{rh}=\frac1r\sqrt{1-\frac{\ell^4}{r^4}},&
\delta&=\frac{d'}{dh}=\frac{r^4+\ell^4}{r^5\sqrt{1-\ell^4/r^4}} .
\end{aligned}
\end{equation}
The radial components of the Levi-Civita connection are
\begin{equation}
\omega_{8i}=-\alpha e^i\ (i=1,2),\quad
\omega_{8i}=-\beta e^i\ (i=3,4),\quad
\omega_{8i}=-\gamma e^i\ (i=5,6),\quad
\omega_{87}=-\delta e^7,
\end{equation}
and the remaining non-zero components are
\begin{equation}
\renewcommand{\arraystretch}{1.6}
\begin{array}{llll}
\omega_{12}=\Bigl(\dfrac1{2d}-\dfrac d{a^2}\Bigr)e^7+\dfrac32Q,
&\omega_{34}=\Bigl(-\dfrac1{2d}+\dfrac d{b^2}\Bigr)e^7+\dfrac32Q,
&\omega_{56}=\Bigl(\dfrac1d-\gamma\Bigr)e^7,
&\\
\omega_{17}=-\dfrac d{a^2}e^2,
&\omega_{27}=\dfrac d{a^2}e^1,
&\omega_{37}=\dfrac d{b^2}e^4,
&\omega_{47}=-\dfrac d{b^2}e^3,\\
\omega_{15}=\beta e^3,
&\omega_{16}=-\beta e^4,
&\omega_{25}=\beta e^4,
&\omega_{26}=\beta e^3,\\
\omega_{35}=-\alpha e^1,
&\omega_{36}=-\alpha e^2,
&\omega_{45}=-\alpha e^2,
&\omega_{46}=\alpha e^1,\\
\omega_{57}=-\gamma e^6,
&\omega_{67}=\gamma e^5 .
&&
\end{array}
\label{tcp:spin-connection}
\end{equation}

\subsection{The natural twist}
\label{tcp:subsec:twist}

On $T^*\CP^2$ there is no $L^2$ harmonic two-form to play the role of
the Eguchi--Hanson twist: the metric is asymptotically conical, so
$L^2$ harmonic two-forms correspond to $H^2_c(T^*\CP^2)\cong
H_6(T^*\CP^2)=0$ \cite{HauselHunsickerMazzeo:2004}; see also \cite{Hitchin:2000}.  The natural connection is instead the one
singled out by the quotient construction: the first term in
\eqref{tcp:last-terms} shows that
\begin{equation}\label{tcp:one-form-potential}
\Theta=Q+\frac{\ell^2}{r^2}\lambda
\end{equation}
is the connection on the quotienting circle bundle defined by the
orthogonal complement of its orbits.  We twist by
\begin{equation}\label{tcp:line-bundle-covariant-derivative}
\nabla^{(n)}=\nabla+\mathcal A_n,
\qquad
\mathcal A_n=\im n\,\Theta ,
\end{equation}
with twisting charge $n$.

\paragraph{The curvature is harmonic.}
The metric dual of the Killing vector that generates the $\lambda$
circle is $A_{\rm K}=d^2\lambda$.  On a Ricci-flat manifold the
differential of a Killing one-form is harmonic, and so is a parallel
K\"ahler form.  Since $A_{\rm K}-A_J=-\frac{\ell^2}4\Theta$, the
curvature
\begin{equation}\label{tcp:G2-Theta-curvature-relation}
\mathcal F_n=d\mathcal A_n=\im n\,d\Theta,
\qquad
d\Theta=-\frac4{\ell^2}\bigl(dA_{\rm K}-J_1\bigr),
\end{equation}
is harmonic; $d\Theta$ is proportional to the harmonic form of
\cite{Cvetic:2001zb}.  Explicitly, by \eqref{tcp:dQ-dlambda},
\begin{equation}\label{tcp:Theta-curvature-coordinate}
d\Theta=-\frac{2\ell^2}{r^3}\,dr\wedge\lambda
+2\Bigl(1+\frac{\ell^2}{r^2}\Bigr)\mu_1\wedge\mu_2
+2\Bigl(1-\frac{\ell^2}{r^2}\Bigr)\Sigma_1\wedge\Sigma_2
+\frac{4\ell^2}{r^2}\nu_1\wedge\nu_2 ,
\end{equation}
or, in the orthonormal co-frame,
\begin{equation}\label{tcp:Theta-curvature-orthonormal}
d\Theta=4\Bigl[-\frac{\ell^2}{r^4}(e^{87}-e^{56})
+\frac1{r^2}(e^{12}+e^{34})\Bigr].
\end{equation}
The curvature is smooth at the bolt and decays as $r^{-2}$, but it is
not square integrable in eight dimensions.

\paragraph{The curvature lies in $\mathfrak{sp}(2)$.}
Clifford multiplication by \eqref{tcp:Theta-curvature-orthonormal}
annihilates the three parallel spinors of the hyper-K\"ahler metric;
this is checked directly in Section~\ref{tcp:subsec:hyperkahler-full-kernel},
see \eqref{tcp:eq:curvature-kills-parallel-spinors}.  Since
$\mathfrak{sp}(2)\subset\mathfrak{so}(8)$ is the subalgebra
annihilating the parallel spinors, $d\Theta$ takes values in
$\mathfrak{sp}(2)$.  Equivalently, it is primitive of type $(1,1)$ for
every complex structure of the hyper-K\"ahler family, i.e.\ the
connection is hyperholomorphic.  This property is what makes the
parallel spinors useful in Section~\ref{tcp:subsec:hyperkahler-full-kernel}.

\paragraph{Quantisation.}
At $r=\ell$ the form $\Theta$ restricts to $Q+\lambda$, and
\begin{equation}\label{tcp:Theta-bolt-restriction}
d\Theta\big|_{\CP^2}=d(Q+\lambda)
=4(\mu_1\wedge\mu_2+\nu_1\wedge\nu_2)=2\,\omega_{\CP^2},
\end{equation}
where $\omega_{\CP^2}$ is the Fubini--Study form
\eqref{app:eq:cp2-Kahler-form}, normalised so that
$[\omega_{\CP^2}/2\pi]=c_1(\mathcal O(1))$.  Since $T^*\CP^2$
retracts onto its zero section,
\begin{equation}\label{tcp:c1}
c_1(L_n)=\Bigl[\frac{\im\mathcal F_n}{2\pi}\Bigr]=-2n\,c_1(\mathcal O(1)),
\end{equation}
so the connection is defined on a line bundle precisely when
$2n\in\Z$, and the twisting bundle is the pull-back of
$\mathcal O(-2n)$ from the bolt.  Since $H^2(T^*\CP^2;\Z)\cong\Z$,
these are all the line bundles on $T^*\CP^2$.

\subsection{The twisted Dirac operator}
\label{tcp:subsec:dirac}

We use the Clifford conventions of Appendix~\ref{app:sec:clifford},
with $\Gamma^8$ the radial Clifford matrix.  The twisted Dirac operator
is
\begin{equation}\label{tcp:one-form-twisted-Dirac}
D^{(n)}=\Gamma^A\mathcal E_A{}^\mu
\Bigl(\partial_\mu+\frac14\omega_\mu{}^{BC}\Gamma^B\Gamma^C
+\mathcal A_{n,\mu}\Bigr)
=\begin{pmatrix}0&D_-^{(n)}\\ D_+^{(n)}&0\end{pmatrix},
\end{equation}
where $\mathcal E_A$ is the frame dual to $e^A$.  We describe spinors
as equivariant functions on ${\rm SU}(3)\times(\ell,\infty)$, in the
manner recalled in Section~\ref{sec:intro-method}.  The form $Q$ is
the connection in the isotropy direction, so its part of
$\mathcal A_n$ and of the spin connection enters only through the
equivariance condition below.  The remaining part,
$\im n\ell^2r^{-2}\lambda=\im n\ell^2r^{-2}d^{-1}e^7$, contributes
\begin{equation}\label{tcp:one-form-chiral-Diracs}
D_+^{(n)}=D_++\im\frac{n\ell^2}{r^2d}L_7,
\qquad
D_-^{(n)}=D_--\im\frac{n\ell^2}{r^2d}L_7,
\end{equation}
where $D_\pm$ are the chiral parts of the untwisted operator.

\paragraph{Root operators.}
Let $X^1,\dots,X^8$ be the invariant vector fields dual to
$\mu_1,\mu_2,\Sigma_1,\Sigma_2,\nu_1,\nu_2,\lambda,Q$.  This ordering
differs from that of Appendix~\ref{app:sec:su3} by exchanging the pairs
$(3,4)$ and $(5,6)$, and in terms of the root operators of
Table~\ref{tab:su3-commutators},
\begin{equation}\label{tcp:X-roots}
X^1=\tfrac12(E_{12}-F_{12}),\quad
X^2=\tfrac1{2\im}(E_{12}+F_{12}),\quad
X^3=\tfrac12(E_2-F_2),\quad
X^4=\tfrac1{2\im}(E_2+F_2),
\end{equation}
\begin{equation*}
X^5=\tfrac12(E_1-F_1),\quad
X^6=\tfrac1{2\im}(E_1+F_1),\quad
X^7=-\im H_1 .
\end{equation*}
The orthonormal frame is
$\mathcal E_8=h^{-1}\partial_r$, $\mathcal E_7=d^{-1}X^7$,
$\mathcal E_{1,2}=a^{-1}X^{1,2}$, $\mathcal E_{3,4}=b^{-1}X^{3,4}$,
$\mathcal E_{5,6}=r^{-1}X^{5,6}$.  The only direct effect of the twist
on the horizontal operator is the shift
\begin{equation}\label{tcp:one-form-radial-shift}
\frac1dL_7X^7\longmapsto
\frac1dL_7\Bigl(X^7+\im n\frac{\ell^2}{r^2}\Bigr)
=-\frac\im dL_7\Bigl(H_1-n\frac{\ell^2}{r^2}\Bigr)
\end{equation}
in $D_+^{(n)}$, with the opposite sign in $D_-^{(n)}$.  The twisting
charge thus enters the radial equations through a shift of the $H_1$
weight that equals $n$ at the bolt and decays as $r^{-2}$.

\paragraph{Equivariance.}
The $Q$ components of the spin connection and of $\mathcal A_n$ give
\begin{equation}\label{tcp:one-form-equivariance-X8}
X^8\Psi=-\frac34(\Gamma^{12}+\Gamma^{34})\Psi-\im n\Psi .
\end{equation}
With $L_Q=-\frac12(L_1L_2+L_3L_4)$ one has
$\Gamma^{12}+\Gamma^{34}={\rm diag}(2L_Q,2L_Q)$, and in the $L_7$
eigenbasis \eqref{tcp:eq:spinor-parametrisation}
\begin{equation}
L_Qz_I=\im s_Iz_I,\qquad L_Q\tilde z_I=-\im s_I\tilde z_I,
\qquad
s_0=1,\quad s_1=s_2=0,\quad s_3=-1,
\end{equation}
with $z_0=z$, $\tilde z_0=\tilde z$.  With $H_2=\im X^8/\sqrt3$ and
\eqref{app:eq:su3-dynkin-cartan}, the equivariance condition fixes the
Dynkin labels $(u_I,v_I)$ of the weight carried by each component:
\begin{equation}\label{tcp:equivariance-ab}
u_I+2v_I=3s_I+2n,
\qquad
\tilde u_I+2\tilde v_I=-3s_I+2n .
\end{equation}
The shift by $2n$ is independent of $r$, because the coefficient of
$Q$ in $\Theta$ is constant.  The full operator $D_\pm^{(n)}$ is
written in block form in Section~\ref{tcp:subsec:chiral-equations},
after its radial parts have been put in the standard form of the next
subsection.

\subsection{The radial equation and the $L^2$ conditions}
\label{tcp:subsec:universal-radial}

All separated radial equations below are of the form
$\mathcal R_{(A,B,C,D)}f=0$ with
\begin{equation}\label{tcp:general-one-form-radial}
\mathcal R_{(A,B,C,D)}
=r^2\Bigl(1-\frac{\ell^4}{r^4}\Bigr)\frac{d}{dr}
+Ar+\frac{B\ell^2}r+\frac{C\ell^4}{r^3}+Dr ,
\end{equation}
where $A$ comes from the $H_1$ weight and $B,C,D$ from the twist and
the spin connection.  The solution is
\begin{equation}\label{tcp:general-one-form-solution}
f(r)=r^C(r^4-\ell^4)^{-\frac{A+C+D}4}
\Bigl(\frac{r^2-\ell^2}{r^2+\ell^2}\Bigr)^{-\frac B4},
\end{equation}
up to a constant.  The volume form is proportional to
$r^3(r^4-\ell^4)\,dr$ times the volume form of $N^{1,1}$.  At infinity
$f\sim r^{-(A+D)}$, and near the bolt
$f\sim(r-\ell)^{-(A+B+C+D)/4}$ with volume
$\sim(r-\ell)\,d(r-\ell)$, so $f$ is square integrable if and only if
\begin{equation}\label{tcp:one-form-complete-L2-test}
A+D>4,
\qquad
A+B+C+D<4 .
\end{equation}
The twisting charge does not enter the condition at infinity, since the
horizontal part of the connection decays as $r^{-2}$.

\section{Dirac zero modes on \(T^*\CP^2\)}
\label{tcp:sec:dirac-zero-modes}

In this section we determine the $L^2$ kernel of the twisted Dirac
operator of Section~\ref{tcp:subsec:dirac}.  The separated
extremal-weight ansatz produces candidate zero modes easily; the real
work is to show that there are no others, i.e.\ that no zero mode is
built from cancellations between different spinor components.  The
result is the following, which contains Theorem~\ref{thm:intro-tcp2}.

\begin{theorem}\label{tcp:thm:main}
Let $n\in\frac12\Z$, and let $D^{(n)}_\pm$ be the chiral parts of the
Dirac operator of the Calabi metric on $T^*\CP^2$ twisted by the
natural connection with charge $n$.
\begin{enumerate}
\item $\ker_{L^2}D_-^{(n)}=0$.
\item Every $L^2$ zero mode of $D_+^{(n)}$ has a single non-zero
  component, $z_3$ if $n>0$ and $\tz_3$ if $n<0$, in the notation of
  \eqref{tcp:eq:spinor-parametrisation}.  As a representation of
  ${\rm SU}(3)$,
  \begin{equation}\label{tcp:Dplus-one-form-summary}
  \ker_{L^2}D_+^{(n)}\cong
  \begin{cases}
   \displaystyle\bigoplus_{\substack{p,q\geq0\\p+2q=2n-3}}V_{(p,q)}
     &\text{in }z_3,\quad n>0,\\[6mm]
   \displaystyle\bigoplus_{\substack{p,q\geq0\\2p+q=-2n-3}}V_{(p,q)}
     &\text{in }\tz_3,\quad n<0.
  \end{cases}
  \end{equation}
  The mode in $V_{(p,q)}$ is a highest-weight matrix coefficient of
  $V_{(p,q)}$ (lowest-weight for $\tz_3$) times the radial profile
  \begin{equation}\label{tcp:z3-radial-profile}
   z_3\propto\frac{(r^2-\ell^2)^{q/2}}{r\,(r^2+\ell^2)^{(p+q+4)/2}},
   \qquad
   \tz_3\propto\frac{(r^2-\ell^2)^{p/2}}{r\,(r^2+\ell^2)^{(p+q+4)/2}}.
  \end{equation}
\item Consequently
  \begin{equation}\label{tcp:Dplus-kernel-dimension}
  \dim\ker_{L^2}D_+^{(n)}=
  \begin{cases}
   0,& |n|<\frac32,\\[1mm]
   \frac14\,n^2(n^2-1),& |n|\geq2,\ n\in\Z,\\[1mm]
   \frac14\bigl(n^2-\frac14\bigr)^2,& |n|\geq\frac32,\
     n\in\Z+\frac12.
  \end{cases}
  \end{equation}
\end{enumerate}
\end{theorem}

Part~1 is proved in Appendix~\ref{tcp:app:hk}
(Theorem~\ref{tcp:thm:sp1-invariance}) by an argument of a different
character, which uses the ${\rm Sp}(1)$ action of the three K\"ahler
forms on spinors.  Parts~2 and~3 are proved in this section in three
steps.  First, the three parallel spinors of the hyper-K\"ahler metric
are annihilated by the twisting curvature, which forces every zero
mode to be orthogonal to them and eliminates three of the eight
components (Section~\ref{tcp:subsec:hyperkahler-full-kernel}).
Second, a weighted square of the Dirac operator on the remaining five
components shows that each component is separately annihilated by its
radial operator and by the relevant root operators
(Section~\ref{tcp:subsec:positive-termwise-structure}).  Third, these
separated equations are solved by extremal weights
(Section~\ref{tcp:subsec:sector-analysis}).  The equations themselves
are written in Section~\ref{tcp:subsec:chiral-equations}.

\subsection{The chiral equations}
\label{tcp:subsec:chiral-equations}

Each chiral spinor space $S_\pm$ is eight-dimensional.  We split both
into the eigenspaces of the Clifford element $L_7$ of
Appendix~\ref{app:sec:clifford}, using the projectors
\begin{equation}\label{tcp:eq:L7-projectors}
 P_\pm=\tfrac12(\mathrm{Id}\mp\im L_7),\qquad
 E_\pm=P_\pm S_+\ \text{or}\ P_\pm S_-,\qquad
 L_7|_{E_\pm}=\pm\im .
\end{equation}
Each $E_\pm$ is four-dimensional.  (The labels $\pm$ on $E_\pm$ refer to
$L_7$, not to eight-dimensional chirality.)  This splitting is adapted
to the operator: as we explain below, the radial derivative, the
$X^7$ term and the twist preserve $E_\pm$, while the angular terms,
together with one algebraic term from the spin connection, exchange
$E_+$ and $E_-$.

Concretely, a positive-chirality spinor $\psi=\psi_++\psi_-$ and a
negative-chirality spinor $\phi=\phi_++\phi_-$, with $\psi_\pm,\phi_\pm$
in $E_\pm$, are parametrised by eight functions each:
\begin{equation}\label{tcp:eq:spinor-parametrisation}
\begin{aligned}
\psi_+&=(z,z_1,\im z_1,z_2,\im z_2,z_3,-\im z_3,-\im z),&
\psi_-&=(\tz,\tz_1,-\im\tz_1,\tz_2,-\im\tz_2,\tz_3,\im\tz_3,\im\tz),\\
\phi_+&=(w,w_1,\im w_1,w_2,\im w_2,w_3,-\im w_3,-\im w),&
\phi_-&=(\tw,\tw_1,-\im\tw_1,\tw_2,-\im\tw_2,\tw_3,\im\tw_3,\im\tw),
\end{aligned}
\end{equation}
The tilde marks the
$E_-$ components.  We collect them in the columns
\begin{equation}
 \mathbf z=(z,z_1,z_2,z_3)^T,\quad
 \widetilde{\mathbf z}=(\tz,\tz_1,\tz_2,\tz_3)^T,\qquad
 \mathbf w=(w,w_1,w_2,w_3)^T,\quad
 \widetilde{\mathbf w}=(\tw,\tw_1,\tw_2,\tw_3)^T.
\end{equation}
Since $D_+^{(n)}$ maps $S_+$ to $S_-$, the components of
$D_+^{(n)}\psi$ are written in the parametrisation of $\phi$; the
components of $D_-^{(n)}\phi$ are written in that of $\psi$.

The entries of $D_\pm^{(n)}$ in these components come from the terms of
\eqref{tcp:one-form-twisted-Dirac}, with the frame
$\mathcal E_A$ of Section~\ref{tcp:subsec:dirac}.  The radial
derivative appears as $h^{-1}\partial_r$.  The vector fields
$X^1,\dots,X^6$, i.e.\ the root operators \eqref{tcp:X-roots}, appear
divided by the metric coefficients $a$, $b$ and $r$ of
\eqref{tcp:coframe}; they map $E_\pm$ to $E_\mp$ and make up the off-diagonal blocks below.  The
vector field $X^7=-\im H_1$ appears divided by $d$, together with the
twist shift \eqref{tcp:one-form-radial-shift}.  Since
$h^{-1}=2ab/r^2$ and $d=ab/r$, all terms that act diagonally on the
components can be collected as $\frac1{2ab}\mathcal R_{(A,B,C,D)}$,
with $\mathcal R$ as in \eqref{tcp:general-one-form-radial}: the
derivative gives $r^2(1-\ell^4/r^4)\partial_r=2ab\,h^{-1}\partial_r$;
the $H_1$ term gives $Ar$ with $A=\pm2H_1$; the twist gives
$B\ell^2/r$ with $\mp2n$ in $B$; and the spin connection gives the
rest of $B$ and the labels $C,D$.  On a state of Dynkin weight $(u,v)$,
$H_1$ acts as $u/2$, so $A=\pm u$.

\paragraph{Positive chirality.}
The equation $D_+^{(n)}\psi=0$ reads
\begin{equation}\label{tcp:Dplus-one-form-block}
 \begin{pmatrix}
  \mathbf R&\widetilde{\mathbf A}\\
  \mathbf A&\widetilde{\mathbf R}
 \end{pmatrix}
 \begin{pmatrix}\mathbf z\\ \widetilde{\mathbf z}\end{pmatrix}=0,
\end{equation}
where the upper and lower rows are the $E_+$ and $E_-$ components of
$D_+^{(n)}\psi$.  The diagonal blocks are radial:
\begin{align}
 \mathbf R&=\frac1{2ab}\operatorname{diag}\left(
  \mathcal R_{(2H_1,\,1-2n,\,-1,\,5)},
  \mathcal R_{(2H_1,\,-2n,\,0,\,0)},
  \mathcal R_{(2H_1,\,-2n,\,0,\,4)},
  \mathcal R_{(2H_1,\,-1-2n,\,-1,\,5)}
 \right),\nonumber\\
 \widetilde{\mathbf R}&=\frac1{2ab}\operatorname{diag}\left(
  \mathcal R_{(-2H_1,\,1+2n,\,-1,\,5)},
  \mathcal R_{(-2H_1,\,2n,\,0,\,0)},
  \mathcal R_{(-2H_1,\,2n,\,0,\,4)},
  \mathcal R_{(-2H_1,\,2n-1,\,-1,\,5)}
 \right).
 \label{tcp:Dplus-one-form-radial-blocks}
\end{align}
The off-diagonal blocks contain the
angular operators and an algebraic coupling between $z_2$ and $\tz_2$:
\begin{align}
 \widetilde{\mathbf A}&=
 \begin{pmatrix}
  0&F_{12}/a&F_2/b&-E_1/r\\
  -F_{12}/a&0&\im F_1/r&\im E_2/b\\
  -F_2/b&-\im F_1/r&-2\im r/(ab)&-\im E_{12}/a\\
  E_1/r&-\im E_2/b&\im E_{12}/a&0
 \end{pmatrix},\nonumber\\[2mm]
 \mathbf A&=
 \begin{pmatrix}
  0&-E_{12}/a&-E_2/b&F_1/r\\
  E_{12}/a&0&\im E_1/r&\im F_2/b\\
  E_2/b&-\im E_1/r&2\im r/(ab)&-\im F_{12}/a\\
  -F_1/r&-\im F_2/b&\im F_{12}/a&0
 \end{pmatrix}.
 \label{tcp:Dplus-one-form-angular-blocks}
\end{align}
Since $F_\alpha^\dagger=E_\alpha$ (Appendix~\ref{app:sec:su3}),
$\widetilde{\mathbf A}=\mathbf A^\dagger$ as operators on the angular
Hilbert space.

\paragraph{Negative chirality.}
Since $D_-^{(n)}=-(D_+^{(n)})^\dagger$, the equation
$D_-^{(n)}\phi=0$ reads
\begin{equation}\label{tcp:Dminus-one-form-block}
 \begin{pmatrix}
  \mathbf S&-\widetilde{\mathbf A}\\
  -\mathbf A&\widetilde{\mathbf S}
 \end{pmatrix}
 \begin{pmatrix}\mathbf w\\ \widetilde{\mathbf w}\end{pmatrix}=0,
\end{equation}
where again the upper and lower rows are the $E_+$ and $E_-$
components, and the angular blocks are those of
\eqref{tcp:Dplus-one-form-angular-blocks}.
For the volume form $r^3(r^4-\ell^4)\,dr$, minus the formal adjoint of
$\frac1{2ab}\mathcal R_{(A,B,C,D)}$ is
$\frac1{2ab}\mathcal R_{(-A,-B,-1-C,7-D)}$, and applying this rule to
\eqref{tcp:Dplus-one-form-radial-blocks} gives
\begin{align}
 \mathbf S&=\frac1{2ab}\operatorname{diag}\left(
  \mathcal R_{(-2H_1,\,2n-1,\,0,\,2)},
  \mathcal R_{(-2H_1,\,2n,\,-1,\,7)},
  \mathcal R_{(-2H_1,\,2n,\,-1,\,3)},
  \mathcal R_{(-2H_1,\,1+2n,\,0,\,2)}
 \right),\nonumber\\
 \widetilde{\mathbf S}&=\frac1{2ab}\operatorname{diag}\left(
  \mathcal R_{(2H_1,\,-1-2n,\,0,\,2)},
  \mathcal R_{(2H_1,\,-2n,\,-1,\,7)},
  \mathcal R_{(2H_1,\,-2n,\,-1,\,3)},
  \mathcal R_{(2H_1,\,1-2n,\,0,\,2)}
 \right).
 \label{tcp:Dminus-one-form-radial-blocks}
\end{align}
The negative-chirality equations are used below only to form the
square $D_-D_+$, and in Remark~\ref{tcp:rem:negative-separated}.

\subsection{Parallel spinors and the reduction to five components}
\label{tcp:subsec:hyperkahler-full-kernel}

A hyper-K\"ahler metric in real dimension eight has three parallel
positive-chirality spinors.  We show that the twisting curvature
annihilates them, and deduce that every $L^2$ zero mode is orthogonal
to them.  This removes three of the eight components at once, for
every representation and every charge.  The same constraints follow
from the ${\rm Sp}(1)$ argument of Appendix~\ref{tcp:app:hk}.

Let $\varepsilon_0,\ldots,\varepsilon_7$ be the standard basis of the
positive-chirality spinor space of Appendix~\ref{app:sec:clifford}.
In the invariant trivialisation the parallel spinors span
\begin{equation}\label{tcp:eq:three-parallel-spinors}
 \mathcal P=\operatorname{span}_{\mathbb C}
 \{\varepsilon_1,\varepsilon_2,\varepsilon_3-\varepsilon_4\}.
\end{equation}
Indeed, substituting the Clifford matrices into the spin connection
shows that every connection coefficient, including the coefficient of
$Q$, annihilates these three vectors, and the isotropy group fixes
them.  Clifford multiplication by the twisting curvature
\eqref{tcp:Theta-curvature-orthonormal} also annihilates them:
\begin{equation}\label{tcp:eq:curvature-kills-parallel-spinors}
 \operatorname{cl}(d\Theta)\big|_{\mathcal P}=0.
\end{equation}
Both statements hold at every radius and for every charge.  The
second is the statement of Section~\ref{tcp:subsec:twist} that
$d\Theta$ takes values in $\mathfrak{sp}(2)$, the subalgebra of
$\mathfrak{so}(8)$ fixing $\mathcal P$.

By \eqref{tcp:eq:spinor-parametrisation}, the entries of
$\psi=\sum_k\psi_k\varepsilon_k$ along
$\varepsilon_1,\ldots,\varepsilon_4$ are
\begin{equation}\label{tcp:eq:entries-1234}
 \psi_1=z_1+\tz_1,\qquad
 \psi_2=\im(z_1-\tz_1),\qquad
 \psi_3=z_2+\tz_2,\qquad
 \psi_4=\im(z_2-\tz_2).
\end{equation}
The inner products of $\psi$ with the basis of $\mathcal P$ are
therefore $\psi_1$, $\psi_2$ and
\begin{equation}\label{tcp:eq:parallel-inner-products}
 \psi_3-\psi_4=(1-\im)z_2+(1+\im)\tz_2=(1-\im)(z_2+\im\tz_2).
\end{equation}

\begin{lemma}\label{tcp:lem:parallel-constraints}
Every $L^2$ zero mode of $D_+^{(n)}$ is pointwise orthogonal to
$\mathcal P$, i.e.
\begin{equation}\label{tcp:eq:full-kernel-parallel-constraints}
 z_1=\tz_1=0,\qquad z_2+\im\tz_2=0.
\end{equation}
\end{lemma}

\begin{proof}
Let $\Pi$ be the orthogonal projection onto $\mathcal P$, extended by
the identity on the line-bundle factor; it is parallel.  In the
Lichnerowicz formula
$(D^{(n)})^\dagger D^{(n)}=\nabla_n^*\nabla_n+\mathcal C_n$ the
scalar-curvature term vanishes, and $\mathcal C_n$, the Clifford action
of the twisting curvature, satisfies $\mathcal C_n\Pi=\Pi\mathcal
C_n=0$ by \eqref{tcp:eq:curvature-kills-parallel-spinors}.  Since $\Pi$
commutes with $\nabla_n^*\nabla_n$, a zero mode $\psi$ satisfies
$\nabla_n^*\nabla_n(\Pi\psi)=0$.  Let $\chi_k$ be compactly supported
cutoffs equal to one on the ball of radius $k$, with
$|d\chi_k|\leq C/k$.  Testing against $\chi_k^2\Pi\psi$ and using
Cauchy--Schwarz gives
\[
 \int\chi_k^2|\nabla_n(\Pi\psi)|^2\leq4\int|d\chi_k|^2|\Pi\psi|^2
 \longrightarrow0 .
\]
Hence $\Pi\psi$ is parallel, so $|\Pi\psi|$ is constant, and square
integrability on a manifold of infinite volume gives $\Pi\psi=0$.  By
\eqref{tcp:eq:entries-1234} and \eqref{tcp:eq:parallel-inner-products}
this is \eqref{tcp:eq:full-kernel-parallel-constraints}.
\end{proof}

\paragraph{The five-component system.}
Set $\zeta=z_2$, so that $\tz_2=\im\zeta$, and write
$R_j,\widetilde R_j$ ($j=0,2,3$) for the entries of
\eqref{tcp:Dplus-one-form-radial-blocks} acting on $z,z_2,z_3$ and
$\tz,\tz_2,\tz_3$.  With \eqref{tcp:eq:full-kernel-parallel-constraints},
the eight rows of \eqref{tcp:Dplus-one-form-block} become
\begin{align}
 R_0z+\frac{\im F_2}b\zeta-\frac{E_1}r\tz_3&=0,
 \nonumber\\
 -\frac{F_{12}}a\tz-\frac{F_1}r\zeta
                 +\frac{\im E_2}b\tz_3&=0,
 \nonumber\\
 \Bigl(R_2+\frac{2r}{ab}\Bigr)\zeta
       -\frac{F_2}b\tz-\frac{\im E_{12}}a\tz_3&=0,
 \nonumber\\
 R_3z_3+\frac{E_1}r\tz-\frac{E_{12}}a\zeta&=0,
 \nonumber\\
 \widetilde R_0\tz-\frac{E_2}b\zeta+\frac{F_1}r z_3&=0,
 \nonumber\\
 \frac{E_{12}}a z+\frac{\im E_1}r\zeta+\frac{\im F_2}b z_3&=0,
 \nonumber\\
 \frac{E_2}b z+\im\Bigl(\widetilde R_2+\frac{2r}{ab}\Bigr)\zeta
                         -\frac{\im F_{12}}a z_3&=0,
 \nonumber\\
 \widetilde R_3\tz_3-\frac{F_1}r z
                         +\frac{\im F_{12}}a\zeta&=0.
 \label{tcp:eq:primitive-five-component-system}
\end{align}
These are eight equations for the five functions
$z,\zeta,z_3,\tz,\tz_3$.  The second and sixth rows, which came from
the $z_1$ and $\tz_1$ rows, contain no radial derivative but must be
kept: they contribute to the square used in the next subsection.

\subsection{Term-by-term vanishing}
\label{tcp:subsec:positive-termwise-structure}

We now show that the five-component system admits no solutions built
from cancellations between components.  The method is the one used for
Eguchi--Hanson in \cite[Appendix~F]{KrasnovCP1CP2}: square the
operator, add a multiple of the first-order equation chosen to cancel
all mixed terms, and integrate by parts with respect to a modified
radial measure.  Here the weight is a positive semidefinite diagonal
matrix, and one of its entries grows like $r^4$, so an additional decay
estimate is needed to remove the cutoffs.

\begin{proposition}\label{tcp:prop:termwise}
Every $L^2$ zero mode of $D_+^{(n)}$ has $\zeta=0$, and its remaining
components satisfy
\begin{equation}\label{tcp:eq:five-extremal-termwise}
\begin{aligned}
 &R_3z_3=F_1z_3=F_2z_3=F_{12}z_3=0,&\qquad
 &\widetilde R_3\tz_3=E_1\tz_3=E_2\tz_3=E_{12}\tz_3=0,\\
 &R_0z=F_1z=E_2z=E_{12}z=0,&\qquad
 &\widetilde R_0\tz=E_1\tz=F_2\tz=F_{12}\tz=0.
\end{aligned}
\end{equation}
\end{proposition}

The proof occupies the rest of this subsection.  Throughout,
$\langle\cdot,\cdot\rangle$ and $\|\cdot\|$ refer to the Riemannian
measure, which in the radial direction is
\begin{equation}\label{tcp:eq:five-radial-notation}
 \varrho\,dr,\qquad \varrho=r^3(r^4-\ell^4),
\end{equation}
times the invariant angular measure.  We write
$\mathcal D_r=h^{-1}\partial_r$ with $h^{-1}=2ab/r^2$ as in
\eqref{tcp:coframe}, so that $R_j=\mathcal D_r+\upsilon_j$ and
$\widetilde R_j=\mathcal D_r+\widetilde\upsilon_j$ for multiplication
operators $\upsilon_j,\widetilde\upsilon_j$.  Then
\begin{equation}\label{tcp:eq:five-radial-adjoint}
 \mathcal D_r^\dagger=-\mathcal D_r-\tau,
 \qquad
 \tau=(h^{-1})'+h^{-1}\frac{\varrho'}{\varrho}
 =\frac{7r-\ell^4/r^3}{2ab}.
\end{equation}
We suppress the superscript $(n)$.

\paragraph{Step 1: the restricted operator and its square.}
Normalise the middle component by $\eta=\sqrt2\,\zeta$ and put
$\Phi=(z,\eta,z_3,\tz,\tz_3)^T$.  In the ordering
$(z,z_1,z_2,z_3,\tz,\tz_1,\tz_2,\tz_3)$ the inclusion
$\mathbf J\Phi=(z,0,\eta/\sqrt2,z_3,\tz,0,\im\eta/\sqrt2,\tz_3)^T$ is
isometric.  Define
\begin{equation}\label{tcp:eq:five-operator-and-square}
 D_5=\mathbf J^\dagger D_+\mathbf J,
 \qquad
 H_5=\mathbf J^\dagger D_+^\dagger D_+\mathbf J .
\end{equation}
The first projects the output onto the same five directions; the
second keeps all eight output rows before squaring.  Explicitly
\begin{equation}\label{tcp:eq:five-first-order-matrix}
 D_5=\mathcal D_r+\mathbf B_5,\qquad
 \mathbf B_5=
 \begin{pmatrix}
 \upsilon_0&\im F_2/(\sqrt2b)&0&0&-E_1/r\\
 -\im E_2/(\sqrt2b)&4r/(ab)&-F_{12}/(\sqrt2a)&
       -F_2/(\sqrt2b)&-\im E_{12}/(\sqrt2a)\\
 0&-E_{12}/(\sqrt2a)&\upsilon_3&E_1/r&0\\
 0&-E_2/(\sqrt2b)&F_1/r&\widetilde\upsilon_0&0\\
 -F_1/r&\im F_{12}/(\sqrt2a)&0&0&\widetilde\upsilon_3
 \end{pmatrix},
\end{equation}
where the entry $4r/(ab)$ collects the algebraic $z_2$--$\tz_2$
coupling.  The matrix $\mathbf B_5$ is Hermitian.  The
three output rows discarded by $D_5$ contain no derivatives: they are
the second and sixth rows of
\eqref{tcp:eq:primitive-five-component-system}, $C_-$ and $C_+$, and
the combination of the third row with $\im$ times the seventh,
\begin{equation}\label{tcp:eq:five-compatibility-constraint}
 K=\frac{2(rH_1-n\ell^2/r)}{ab}\,\zeta
 -\frac{F_2}{b}\tz-\frac{\im E_{12}}{a}\tz_3
 +\frac{\im E_2}{b}z+\frac{F_{12}}{a}z_3 .
\end{equation}
With $\mathbf C\Phi=(C_-,C_+,K/\sqrt2)^T$ one has
$H_5=D_5^\dagger D_5+\mathbf C^\dagger\mathbf C$, and a zero mode
satisfies $D_5\Phi=0$, $\mathbf C\Phi=0$ and $H_5\Phi=0$.

Multiplying the blocks of \eqref{tcp:Dplus-one-form-block} and
\eqref{tcp:Dminus-one-form-block} and using the commutators of
Appendix~\ref{app:sec:su3} gives
\begin{equation}\label{tcp:eq:five-square-matrix}
 H_5=
 \begin{pmatrix}
 \mathcal H_0&\im c_1 F_2&0&0&-c_3 E_1\\
 -\im c_1 E_2&\mathcal H_\eta&-c_2 F_{12}&
       -c_1 F_2&-\im c_2 E_{12}\\
 0&-c_2 E_{12}&\mathcal H_3&c_3 E_1&0\\
 0&-c_1 E_2&c_3 F_1&\widetilde{\mathcal H}_0&0\\
 -c_3 F_1&\im c_2 F_{12}&0&0&\widetilde{\mathcal H}_3
 \end{pmatrix},
 \qquad
 c_1=\frac{2\sqrt2\,a}{rb^2},\quad
 c_2=\frac{2\sqrt2\,b}{ra^2},\quad
 c_3=\frac{4ab}{r^4},
\end{equation}
with diagonal entries
\begin{equation}\label{tcp:eq:five-square-diagonal}
 \mathcal H_j=R_j^\dagger R_j+\mathcal A_j,\quad
 \widetilde{\mathcal H}_j=\widetilde R_j^\dagger\widetilde R_j
       +\widetilde{\mathcal A}_j\quad(j=0,3),
 \qquad
 \mathcal H_\eta=\mathcal W^\dagger\mathcal W
       +\mathcal V_\eta^2+\mathcal A_\eta,
\end{equation}
where
\begin{equation}\label{tcp:eq:five-middle-radial-operators}
 \mathcal W=\mathcal D_r+\frac{4r}{ab},
 \qquad
 \mathcal V_\eta=\frac{rH_1-n\ell^2/r}{ab},
\end{equation}
and
\begin{align}
 \mathcal A_0&=\frac{E_1F_1}{r^2}
       +\frac{F_2E_2}{b^2}+\frac{F_{12}E_{12}}{a^2},
 &\widetilde{\mathcal A}_0&=\frac{F_1E_1}{r^2}
       +\frac{E_2F_2}{b^2}+\frac{E_{12}F_{12}}{a^2},
 \nonumber\\
 \mathcal A_3&=\frac{E_1F_1}{r^2}
       +\frac{E_2F_2}{b^2}+\frac{E_{12}F_{12}}{a^2},
 &\widetilde{\mathcal A}_3&=\frac{F_1E_1}{r^2}
       +\frac{F_2E_2}{b^2}+\frac{F_{12}E_{12}}{a^2},
 \nonumber\\
 \mathcal A_\eta&=
 \frac{\{F_1,E_1\}}{2r^2}
 +\frac{\{F_2,E_2\}}{2b^2}
 +\frac{\{F_{12},E_{12}\}}{2a^2}.
 \label{tcp:eq:five-positive-angular-operators}
\end{align}
All five angular operators are non-negative, since
$F_\alpha^\dagger=E_\alpha$.  The off-diagonal entries of $H_5$ contain
no radial derivatives, and are proportional to those of $\mathbf B_5$,
$(H_5)_{ij}=k_{ij}(\mathbf B_5)_{ij}$, with
\begin{equation}\label{tcp:eq:five-square-edge-factors}
 k_{\eta z}=k_{\eta\tz}=\frac{4a}{rb},\qquad
 k_{\eta z_3}=k_{\eta\tz_3}=\frac{4b}{ra},\qquad
 k_{z\tz_3}=k_{z_3\tz}=\frac{4ab}{r^3},
\end{equation}
and the same factors for the transposed entries.

\paragraph{Step 2: a positive semidefinite weight.}
Let
\begin{equation}\label{tcp:eq:five-semidefinite-weight}
 \mathbf G=\operatorname{diag}(g_z,g_\eta,g_3,\tilde g_z,\tilde g_3)
 =\operatorname{diag}(0,\,b^4,\,\ell^2r^2,\,0,\,\ell^2r^2),
\end{equation}
and consider
\begin{equation}\label{tcp:eq:five-weighted-modified-square}
 \mathbf GH_5-h^{-1}\mathbf G'D_5 ,
\end{equation}
which annihilates every zero mode.  For a pair $(i,j)$ of components,
the Hermitian part of \eqref{tcp:eq:five-weighted-modified-square} has
off-diagonal coefficient
$\frac12\bigl[(g_i+g_j)k_{ij}-h^{-1}(g_i+g_j)'\bigr](\mathbf B_5)_{ij}$.
For the three types of pair in \eqref{tcp:eq:five-square-edge-factors}
the sums $g_i+g_j$ are $b^4$, $b^4+\ell^2r^2=a^4$ and $\ell^2r^2$, and
\begin{equation}\label{tcp:eq:five-weight-cancellation}
 h^{-1}\partial_r\log b^4=\frac{4a}{rb},\qquad
 h^{-1}\partial_r\log a^4=\frac{4b}{ra},\qquad
 h^{-1}\partial_r\log r^2=\frac{4ab}{r^3}.
\end{equation}
So every mixed term cancels.  For the diagonal terms, if
$R=\mathcal D_r+\upsilon$ and $g>0$, then
\begin{equation}\label{tcp:eq:five-weighted-radial-adjoint}
 \langle f,(gR^\dagger R-h^{-1}g'R)f\rangle
 =\|\sqrt g\,Rf\|^2
\end{equation}
for compactly supported $f$, by one integration by parts.  Hence, for
$\Phi$ compactly supported in $r>\ell$,
\begin{align}
 \operatorname{Re}\bigl\langle\Phi,
       (\mathbf GH_5-h^{-1}\mathbf G'D_5)\Phi\bigr\rangle
 =\mathfrak E[\Phi]
 :={}&\|b^2\mathcal W\eta\|^2+\|b^2\mathcal V_\eta\eta\|^2
       +\langle\eta,b^4\mathcal A_\eta\eta\rangle
 \nonumber\\
 &+\|\ell rR_3z_3\|^2
       +\langle z_3,\ell^2r^2\mathcal A_3z_3\rangle
 \nonumber\\
 &+\|\ell r\widetilde R_3\tz_3\|^2
       +\langle\tz_3,\ell^2r^2\widetilde{\mathcal A}_3\tz_3\rangle
 \;\geq0.
 \label{tcp:eq:five-positive-energy-identity}
\end{align}
The components $z,\tz$, with zero weight, do not appear; they will be
controlled afterwards by the first-order system.

\paragraph{Step 3: applying the identity to a zero mode.}
The identity \eqref{tcp:eq:five-positive-energy-identity} was derived
for compactly supported $\Phi$, because the integrations by parts
behind it must produce no boundary terms.  A zero mode is not compactly
supported, and we do not know in advance that its weighted energy
$\mathfrak E[\Phi]$ is finite: the weight $b^4$ grows like $r^4$, while
square integrability controls only $\int|\eta|^2\varrho\,dr$.  We
therefore apply the identity to $\chi\Phi$, where $\chi(r)$ is a radial
cutoff function supported in $r>\ell$, and then let $\chi\to1$.

The quantity $\mathfrak E[\chi\Phi]$ can be computed exactly.  It is a
sum of squared norms $\|\sqrt g\,R(\chi f)\|^2$ of first-order radial
operators, plus angular and potential terms that commute with $\chi$.
For each radial term we use the localisation identity familiar from
quantum mechanics (the IMS formula, see \cite[Section~3.1]{CFKS:1987}): since
$R(\chi f)=\chi Rf+h^{-1}\chi'f$ and $\chi$ is real,
\[
 \|\sqrt g\,R(\chi f)\|^2
 =\operatorname{Re}\bigl\langle\chi^2f,
   \bigl(gR^\dagger R-h^{-1}g'R\bigr)f\bigr\rangle
 +\|\sqrt g\,h^{-1}\chi'f\|^2 .
\]
Summing over the components, and recalling from Step~2 that the mixed
terms of $\mathbf GH_5-h^{-1}\mathbf G'D_5$ contain no derivatives and
cancel in the real part, the first terms add up to
$\operatorname{Re}\langle\chi^2\Phi,(\mathbf GH_5-h^{-1}\mathbf
G'D_5)\Phi\rangle$.  This vanishes for a zero mode.  Only the second
terms survive, and with the weights
\eqref{tcp:eq:five-semidefinite-weight} they give
\begin{equation}\label{tcp:eq:five-cutoff-energy-identity}
 \mathfrak E[\chi\Phi]
 =\int_\ell^\infty\varrho\,h^{-2}|\chi'|^2
       \langle\Phi,\mathbf G\Phi\rangle_{\rm ang}\,dr ,
 \qquad
 \langle\Phi,\mathbf G\Phi\rangle_{\rm ang}
 =b^4\|\eta\|^2_{\rm ang}+\ell^2r^2\bigl(\|z_3\|^2_{\rm ang}
   +\|\tz_3\|^2_{\rm ang}\bigr),
\end{equation}
where the subscript denotes the norm on the angular space at fixed $r$.
The bulk of the zero mode has dropped out, and only the region where
$\chi$ varies contributes.  If the right-hand side tends to zero as
$\chi\to1$, then $\mathfrak E[\Phi]=0$: every term of $\mathfrak E$ is
non-negative, $\mathfrak E[\chi\Phi]$ agrees with the energy of $\Phi$
on every compact set where $\chi=1$, and Fatou's lemma applies.

We take $\chi$ to vary in two shells, one near the bolt and one near
infinity, and examine the two contributions.

\emph{Near the bolt.}  Take $\chi$ to rise from $0$ to $1$ on
$\epsilon_0<r-\ell<2\epsilon_0$, with $|\chi'|\leq C/\epsilon_0$.  A
zero mode is smooth, so its components are bounded there.  Since
$\varrho=O(r-\ell)$ and $h^{-2}=1-\ell^4/r^4=O(r-\ell)$, the integrand
in \eqref{tcp:eq:five-cutoff-energy-identity} is
$O(\epsilon_0^2)\cdot O(\epsilon_0^{-2})=O(1)$ on an interval of length
$\epsilon_0$, so this contribution is $O(\epsilon_0)\to0$.

\emph{Near infinity.}  Take $\chi$ to fall from $1$ to $0$ on
$R<r<2R$, with $|\chi'|\leq C/R$.  There $h^{-2}\to1$ and
$\ell^2r^2|\chi'|^2=O(1)$, so the $z_3,\tz_3$ terms are bounded by a
constant times
$\int_R^{2R}(\|z_3\|^2_{\rm ang}+\|\tz_3\|^2_{\rm ang})\varrho\,dr$, the
$L^2$ norm in the shell, which tends to zero.  The $\eta$ term is
different.  Since $b^4\sim r^4/4$, it is of order
\[
 \frac{1}{R^2}\int_R^{2R}r^4\|\eta\|^2_{\rm ang}\,\varrho\,dr
 \;\sim\;R^2\int_R^{2R}\|\eta\|^2_{\rm ang}\,\varrho\,dr .
\]
If $\eta$ decays like $r^{-s}$, the shell integral is of order
$R^{8-2s}$, and the whole term is of order $R^{10-2s}$.  It tends to
zero only if $s>5$, whereas square integrability with $\varrho\sim r^7$
gives only $s>4$.  So the proof is complete once we show that $\eta$
decays faster than square integrability alone requires, by slightly
more than one power of $r$.  This is the content of the next step.  The
other components need no such improvement: the weights of $z_3,\tz_3$
grow only like $r^2$, and $z,\tz$ do not appear at all.

\paragraph{Step 4: extra decay of the middle component.}
\emph{Reduction to ordinary differential equations.}  To speak of the
rate of decay $r^{-s}$ we reduce to ordinary differential equations.
The metric and the twist are ${\rm SU}(3)$-invariant, so the Dirac
operator commutes with the ${\rm SU}(3)$ action and preserves each
isotypic summand of the angular decomposition, i.e.\ the subspace of
angular functions transforming in a given irreducible representation
$V_{(p,q)}$.  The projection of an $L^2$ zero mode to one summand is
again a smooth $L^2$ zero mode, and Steps~3 and~4 can be applied to it
separately.  Within one summand the angular space is
finite-dimensional, the root operators are fixed matrices, and $D_5$
is a system of linear ordinary differential equations in $r$.  The
constants below may depend on the summand.  This does no harm, since
the conclusion $\mathfrak E=0$ is obtained for each summand separately
and hence holds for the zero mode itself.

In a fixed summand $D_5\Phi=0$ has the form
$r\partial_r\Phi+(\mathbf B_\infty+O(r^{-2}))\Phi=0$, with
$\mathbf B_\infty$ a constant matrix and coefficients analytic in
$1/r$.  This is a regular singular point at $r=\infty$, so by the
Frobenius method every solution is a finite sum of terms $r^{-s}$,
possibly multiplied by powers of $\log r$.  Since $\varrho\sim r^7$, a
square-integrable solution can contain only exponents $s>4$, and
\begin{equation}\label{tcp:eq:five-initial-decay}
 \Phi=O(r^{-4-\sigma})\quad\text{for some }\sigma>0 .
\end{equation}

\emph{Which equation to use for $\eta$.}  To improve the decay of $\eta$
we need an equation in which $\eta$ is driven only by weak sources.
The first-order equation $D_5\Phi=0$ is not suitable: its $\eta$ row
couples $\eta$ to $z,\tz,z_3,\tz_3$ with coefficients of order $r^{-1}$,
and integrating it returns only $\eta=O(r^{-4-\sigma})$.  The $\eta$
row of $H_5\Phi=0$ does not suffice either: the couplings in
\eqref{tcp:eq:five-square-matrix} are of order $r^{-2}$, so the source
is $O(r^{-6-\sigma})$, which again allows $s=4+\sigma$.  The right
equation is the $\eta$ row of the combination used in Step~2,
\[
 (\mathbf GH_5-h^{-1}\mathbf G'D_5)\Phi=0 ,
\]
divided by $g_\eta=b^4>0$, namely
$(H_5\Phi)_\eta-\frac{4a}{rb}(D_5\Phi)_\eta=0$.  The weight $\mathbf G$
was chosen so that the mixed terms cancel, and the same cancellation
happens here.  By \eqref{tcp:eq:five-square-edge-factors}, the
couplings of $\eta$ to $z$ and $\tz$ in this row have coefficient
$k_{\eta z}-4a/(rb)=0$, so they drop out completely.  The couplings to
$z_3$ and $\tz_3$ have coefficient
$k_{\eta z_3}-4a/(rb)=4b/(ra)-4a/(rb)=-4\ell^2/(rab)$, two powers of
$r$ smaller than each term separately.  The result is
\begin{equation}\label{tcp:eq:five-middle-decay-equation}
 \Bigl(\mathcal W^\dagger\mathcal W-\frac{4a}{rb}\mathcal W
       +\mathcal V_\eta^2+\mathcal A_\eta\Bigr)\eta
 =-\frac{2\sqrt2\,\ell^2}{ra^2b}
       \bigl(F_{12}z_3+\im E_{12}\tz_3\bigr).
\end{equation}
The coefficient on the right is $O(r^{-4})$, so by
\eqref{tcp:eq:five-initial-decay} the right-hand side is
$O(r^{-8-\sigma})$.

\emph{The indicial roots.}  It remains to see which decay rates the
operator on the left allows.  At large $r$, $h^{-1}=1+O(r^{-4})$,
$\mathcal W=\partial_r+8/r+\dots$ and $a^2\sim b^2\sim r^2/2$, and the
operator on the left becomes
\begin{equation}\label{tcp:eq:five-middle-indicial-operator}
 -\partial_r^2-\frac{11}{r}\partial_r+\frac{\mathcal T-16}{r^2},
 \qquad
 \mathcal T=4H_1^2+\tfrac12\{F_1,E_1\}+\{F_2,E_2\}
            +\{F_{12},E_{12}\}\geq0 ,
\end{equation}
up to terms smaller by a factor $r^{-2}$.  This is an Euler operator.
On an eigenvector of $\mathcal T$ with eigenvalue $t\geq0$ it maps
$r^{-s}$ to $\bigl(t+9-(s-5)^2\bigr)r^{-s-2}$.  The decay rates of
solutions of the homogeneous equation are therefore the indicial roots
$s=5\pm\sqrt{9+t}$, which satisfy $s\leq2$ or $s\geq8$.  There is a
gap: no homogeneous solution decays like $r^{-s}$ with $2<s<8$.

\emph{Conclusion of Step 4.}  Let $r^{-s}$, possibly times a power of
$\log r$, be the leading term of $\eta$ in its Frobenius expansion; by
\eqref{tcp:eq:five-initial-decay}, $s>4$.  Substituted into
\eqref{tcp:eq:five-middle-decay-equation}, it produces the term
$\bigl(t+9-(s-5)^2\bigr)r^{-s-2}$ on the left, and all other terms on
the left are smaller.  This leading term must either vanish, which
requires $s$ to be an indicial root and hence $s\geq8$, or be matched
by the right-hand side, which requires $s+2\geq8+\sigma$.  (If a power
of $\log r$ is present, the same argument applies to the coefficient of
its highest power.)  In either case
\begin{equation}\label{tcp:eq:five-improved-middle-decay}
 \eta=O(r^{-6-\sigma_1})\quad\text{for some }\sigma_1>0 .
\end{equation}
This is more than the rate $s>5$ required in Step~3.  The $\eta$
contribution at infinity is therefore $O(R^{-2-2\sigma_1})$, the
right-hand side of \eqref{tcp:eq:five-cutoff-energy-identity} tends to
zero, and $\mathfrak E[\Phi]=0$.

\paragraph{Step 5: conclusion.}
Every term of \eqref{tcp:eq:five-positive-energy-identity} vanishes.
This gives the first line of \eqref{tcp:eq:five-extremal-termwise} and
$\mathcal W\eta=0$, i.e.
\[
 \Bigl[r^2\Bigl(1-\frac{\ell^4}{r^4}\Bigr)\partial_r+8r\Bigr]\eta=0,
 \qquad
 \eta=\frac{f(g)}{(r^4-\ell^4)^2},
\]
which is not square integrable at the bolt unless $f=0$.  So
$\zeta=0$.  Substituting $\zeta=0$ and the first line of
\eqref{tcp:eq:five-extremal-termwise} into the eight equations
\eqref{tcp:eq:primitive-five-component-system} leaves the second line.
This proves Proposition~\ref{tcp:prop:termwise}.

\subsection{Sector analysis}
\label{tcp:subsec:sector-analysis}

It remains to solve \eqref{tcp:eq:five-extremal-termwise}.  Each
component is annihilated by three root operators.  By the Weyl-group
lookup table \eqref{app:eq:su3-extremal-lookup}, in $V_{(p,q)}$ this
selects a single extremal weight $(u,v)$, which fixes the first radial
label $A=\pm u$.  The equivariance condition \eqref{tcp:equivariance-ab}
\begin{equation}\label{tcp:one-form-equivariance-recalled}
 u_I+2v_I=3s_I+2n,
 \qquad
 \tilde u_I+2\tilde v_I=-3s_I+2n,
 \qquad
 s_0=1,\ s_3=-1,
\end{equation}
then relates $n$ to $(p,q)$, and the radial test
\eqref{tcp:one-form-complete-L2-test}, $A+D>4$ at infinity and
$A+B+C+D<4$ at the bolt, decides square integrability.  The four
sectors are:
\begin{equation}\label{tcp:eq:sector-table}
\renewcommand{\arraystretch}{1.3}
\begin{array}{c|c|c|c|c|c}
 \text{sector}&\text{annihilated by}&(u,v)&(A,B,C,D)&
 \text{equivariance}&\text{bolt}\\ \hline
 z&F_1,E_2,E_{12}&(q,-p-q)&(q,\,1-2n,\,-1,\,5)&
   2n=-2p-q-3&2n>q+1\\
 \tz&E_1,F_2,F_{12}&(-p,p+q)&(p,\,1+2n,\,-1,\,5)&
   2n=p+2q+3&2n<-p-1\\
 z_3&F_1,F_2,F_{12}&(p,q)&(p,\,-1-2n,\,-1,\,5)&
   2n=p+2q+3&2n>p-1\\
 \tz_3&E_1,E_2,E_{12}&(-q,-p)&(q,\,2n-1,\,-1,\,5)&
   2n=-2p-q-3&2n<1-q
\end{array}
\end{equation}
In every sector $A+D\geq5$, so the condition at infinity holds.  In the
$z$ and $\tz$ sectors the equivariance and bolt conditions have
opposite signs of $n$, so these sectors are empty.  In the $z_3$ and
$\tz_3$ sectors equivariance implies the bolt condition.  The solutions
are the highest-weight vectors in $z_3$ for $p+2q=2n-3$ and the
lowest-weight vectors in $\tz_3$ for $2p+q=-2n-3$, and
\eqref{tcp:general-one-form-solution} gives the profiles
\eqref{tcp:z3-radial-profile}.  These modes are smooth at the bolt,
not merely square integrable there.  If $\rho$ is the distance from the
bolt, then $r-\ell=O(\rho^2)$ and a profile
\eqref{tcp:general-one-form-solution} behaves as
$\rho^{-(A+B+C+D)/2}$; for $z_3$ and $\tz_3$ one has $A+B+C+D=-2q$ and
$-2p$, so the profiles vanish as $\rho^q$ and $\rho^p$, matching the
degree of the angular dependence normal to the bolt.  Conversely, a spinor whose only
non-zero component is such a $z_3$ (or $\tz_3$) solves all eight
equations \eqref{tcp:Dplus-one-form-block}, since the entries of its
column in $\mathbf A$ (or $\widetilde{\mathbf A}$) are root operators
that annihilate it.  This proves part~2 of Theorem~\ref{tcp:thm:main}.
Part~3 follows by summing
$\dim V_{(p,q)}=\frac12(p+1)(q+1)(p+q+2)$ over the solutions of
$p+2q=2|n|-3$; the parity of $2n-3$ distinguishes integral from
half-integral charges.  Charge reversal acts by
\[
 n\mapsto-n,\qquad V_{(p,q)}\mapsto V_{(q,p)},\qquad z_3\mapsto\tz_3 .
\]

The first spectra of positive charge are listed in
\eqref{eq:intro-tcp2-table}.  For fixed $n$ only finitely many $(p,q)$
occur, and all radial profiles are products of powers.

\begin{remark}[Separated negative-chirality sectors]
\label{tcp:rem:negative-separated}
The separated extremal-weight ansatz applied to
\eqref{tcp:Dminus-one-form-block} also gives no $L^2$ solutions.  In the
$w,w_3,\tw,\tw_3$ sectors $D=2$ and $A=-p$ or $A=-q$, so $A+D\leq2$
and the condition at infinity fails.  In the $w_1$ and $\tw_1$ sectors
$A=p+q$, $B=\pm2n$, $C=-1$, $D=7$, and equivariance gives $2n=p-q$;
the bolt conditions $p+q\pm2n<-2$ then read $2p<-2$ and $2q<-2$.  In
the coupled $w_2,\tw_2$ sector only $V_{(0,0)}$ with $n=0$ survives,
and $w_2\pm\im\tw_2$ have the profiles $r^{-1}(r^4-\ell^4)^{-3/2}$ and
$r^{-1}(r^4-\ell^4)^{1/2}$, which fail to be $L^2$ at the bolt and at
infinity respectively.  This is consistent with part~1 of
Theorem~\ref{tcp:thm:main}, but does not prove it, since we have not
shown that the separated ansatz is complete in negative chirality.
\end{remark}

\section{The Calabi metric and twisted Dirac operator on $K_{F_{1,2}}$}
\label{main:sec:flag-calabi}

The second example is the canonical bundle of the flag manifold
$F_{1,2}={\rm SU}(3)/{\rm U}(1)^2$.  Unlike $T^*\CP^2$, this is a
canonical bundle over a K\"ahler--Einstein base, so Calabi's
construction of the Ricci-flat metric, its spin connection, the
twisting connection with $L^2$ harmonic curvature and the Dirac
operator are the ones described for a general base in
\cite[Section~2]{KrasnovCP1CP2}.  The radial part of all these
structures depends only on the complex dimension of the base, which is
three, as for $\CP^1\times\CP^2$.  What is specific to the flag
manifold is its K\"ahler--Einstein metric, the base part of the spin
connection, the angular part of the Dirac operator and the equivariance
conditions.  This section records these, in the same order as
Section~\ref{tcp:sec:geometry}, and ends with the radial operator to
which all separated equations reduce.

We use the right-invariant one-forms on ${\rm SU}(3)$ of
Appendix~\ref{app:sec:su3},
\[
 \mu=\mu_1+\im\mu_2,\qquad \nu=\nu_1+\im\nu_2,\qquad
 \Sigma=\Sigma_1+\im\Sigma_2,\qquad Q=\alpha_1+\alpha_2,\qquad
 \lambda=\alpha_1-\alpha_2,
\]
with the Maurer--Cartan equations \eqref{MC-1}--\eqref{MC-2}, and the
invariant complex structure on $F_{1,2}$ for which $\mu,\nu,\Sigma$
are of type $(1,0)$.  We write $\mu_{12}=\mu_1\wedge\mu_2$, and
similarly for $\nu$ and $\Sigma$.

\subsection{The metric}
\label{main:subsec:flag-metric}

\paragraph{The base.}
An invariant metric on $F_{1,2}$ has one free coefficient for each of
the three isotropy summands, spanned by $\mu$, $\nu$ and $\Sigma$.  The
K\"ahler condition fixes their ratios; with the normalisation
convenient for the Calabi construction the metric and its K\"ahler
form are
\begin{equation}
 ds_F^2=4|\mu|^2+2|\nu|^2+2|\Sigma|^2,
 \qquad
 \Omega_F=4\mu_{12}+2\nu_{12}+2\Sigma_{12},
 \label{main:eq:flag-KE-metric}
\end{equation}
and $\operatorname{Ric}(g_F)=2g_F$.  An orthonormal co-frame is
\begin{equation}
 \beta^{1,2}=2\mu_{1,2},\qquad
 \beta^{3,4}=\sqrt2\,\nu_{1,2},\qquad
 \beta^{5,6}=\sqrt2\,\Sigma_{1,2},
 \qquad
 \Omega_F=\beta^{12}+\beta^{34}+\beta^{56}.
 \label{main:eq:flag-beta-frame}
\end{equation}
The real and imaginary parts of \eqref{MC-1} give
\begin{equation}
 dQ=2\mu_{12}+2\Sigma_{12},
 \qquad
 d\lambda=2\mu_{12}+4\nu_{12}-2\Sigma_{12},
 \qquad
 d(3Q+\lambda)=2\Omega_F .
 \label{main:eq:flag-dQ-dlambda}
\end{equation}
Since $\operatorname{Ric}=2g_F$, the Ricci form is $2\Omega_F$, and the
Ricci form is (up to a factor of $\im$) the curvature of the canonical
bundle.  So the last identity says that $3Q+\lambda$ is a connection on
the circle bundle of $K_F$: if $\phi$
is the angle in the fibre of $K_F$,
\begin{equation}
 \eta=d\phi+3Q+\lambda,
 \qquad
 d\eta=2\Omega_F .
 \label{main:eq:flag-eta}
\end{equation}

\paragraph{The Calabi metric.}
Let $R\geq\ell$ be the radial coordinate in the fibre and
\begin{equation}
 f^2(R)=1-\frac{\ell^8}{R^8}.
 \label{main:eq:flag-f}
\end{equation}
The Ricci-flat Calabi metric on $K_F$ is
\begin{equation}
 ds_8^2=\frac{4\,dR^2}{f^2}+\frac{R^2f^2}{4}\eta^2+R^2ds_F^2 ,
 \label{main:eq:flag-Calabi-metric}
\end{equation}
with the zero section, the bolt, at $R=\ell$, where the $\eta$
direction collapses.  We use the orthonormal co-frame
\begin{equation}
 e^a=R\beta^a\quad(a=1,\ldots,6),
 \qquad
 e^7=\frac{Rf}{2}\eta,
 \qquad
 e^8=\frac{2\,dR}{f}.
 \label{main:eq:flag-eight-frame}
\end{equation}

\subsection{Spin connection}
\label{main:subsec:flag-spin-connection}

The spin connection is needed only through the Dirac operator.  Its
components along $Q$ and $\lambda$ will give the equivariance
conditions, and its horizontal components give an algebraic term in
the Dirac operator that has no analogue on $\CP^1\times\CP^2$.  For
the base, with $d\beta^a+\widetilde\omega_{ab}\wedge\beta^b=0$, the
non-zero components are
\begin{equation}
\renewcommand{\arraystretch}{1.5}
\begin{array}{llll}
 \widetilde\omega_{12}=\frac12(3Q+\lambda),&
 \widetilde\omega_{34}=\lambda,&
 \widetilde\omega_{56}=\frac12(3Q-\lambda),&\\
 \widetilde\omega_{13}=\frac12\beta^5,&
 \widetilde\omega_{14}=-\frac12\beta^6,&
 \widetilde\omega_{15}=-\frac12\beta^3,&
 \widetilde\omega_{16}=\frac12\beta^4,\\
 \widetilde\omega_{23}=\frac12\beta^6,&
 \widetilde\omega_{24}=\frac12\beta^5,&
 \widetilde\omega_{25}=-\frac12\beta^4,&
 \widetilde\omega_{26}=-\frac12\beta^3.
\end{array}
\label{main:eq:flag-base-connection}
\end{equation}
The connection of the Calabi metric is obtained from these by the
universal formulas \cite[Section~2.3]{KrasnovCP1CP2},
\begin{equation}\label{main:eq:flag-universal-spin}
 \omega_{ab}=\widetilde\omega_{ab}-\frac{f^2}4J_{ab}\eta,\qquad
 \omega_{a8}=\frac f{2R}e^a,\qquad
 \omega_{a7}=-\frac f{2R}J_{ab}e^b,\qquad
 \omega_{78}=\frac14\Bigl(1+\frac{3\ell^8}{R^8}\Bigr)\eta,
\end{equation}
where $J_{12}=J_{34}=J_{56}=1$ is the complex structure of the base.

\subsection{The natural twist}
\label{main:subsec:flag-U1-twisting}

As for any Calabi metric on a canonical bundle, the invariant two-forms
$d(h(R)\eta)$ are closed, and they are coclosed exactly for $h$
constant and $h\propto R^{-6}$ \cite[Section~2.4]{KrasnovCP1CP2}.  The
second gives the unique invariant $L^2$ harmonic two-form, the analogue
of the Eguchi--Hanson curvature, and we twist by the connection with
this curvature:
\begin{equation}
 \nabla^{(n)}=\nabla+\im n\frac{\ell^6}{R^6}\eta,
 \qquad
 G_n=n\,d\Bigl(\frac{\ell^6}{R^6}\eta\Bigr)
 =n\Bigl(\frac{2\ell^6}{R^6}\Omega_F-\frac{6\ell^6}{R^7}dR\wedge\eta\Bigr).
 \label{main:eq:flag-twisted-derivative}
\end{equation}

\paragraph{Quantisation.}
At the bolt the curvature restricts to $G_1|_F=2\Omega_F$.  Let $C_1,C_2$
be the Schubert curves of the two simple roots, which generate
$H_2(F_{1,2},\Z)\cong\Z^2$.  With the orientations induced by the
complex structure, $\frac1{2\pi}\int_{C_i}\Omega_F=1$, so
$[G_1|_F/2\pi]=2\xi_1+2\xi_2=c_1(F_{1,2})$, where $\xi_1,\xi_2$ is the
dual basis of $H^2(F_{1,2},\Z)$.  In the convention $\nabla+\im A_n$
one has $c_1(L_n)=-[G_n/2\pi]$, so the twisting bundle restricts to
\begin{equation}
 L_n|_F=\mathcal O(-2n,-2n),\qquad n\in\tfrac12\Z ,
 \label{main:eq:flag-bolt-class}
\end{equation}
and half-integral charges are allowed because
$K_F=\mathcal O(-2,-2)$ has the square root $\mathcal O(-1,-1)$.

\paragraph{A smooth gauge at the bolt.}
The potential in \eqref{main:eq:flag-twisted-derivative} is singular at
the bolt, where $\phi$ is not defined, and this matters for the global
conditions on spinors below.  On a base chart write
$\eta=d\phi_i+a_i$ with $a_i=3Q+\lambda$ in a local section, and put
$h=\ell^6/R^6$.  The potential
\begin{equation}\label{main:eq:flag-regular-gauge}
 A^{\rm reg}_{n,i}=n\bigl[(h-1)\eta+a_i\bigr]=nh\eta-n\,d\phi_i
\end{equation}
has the same curvature and is smooth.  Indeed, the base potentials
$na_i$ have the transition functions of $L_n|_F$ when $2n\in\Z$.  If
$\rho$ is the distance from the bolt, the metric gives
$\rho^2=2\ell(R-\ell)+O((R-\ell)^2)$ and
$ds^2_{\rm normal}=d\rho^2+\rho^2d\phi_i^2+\dots$, so $\phi_i$ has
period $2\pi$; and since $h-1=O(\rho^2)$ and $\rho^2d\phi_i=x\,dy-y\,dx$
in Cartesian normal coordinates, $(h-1)\eta$ extends smoothly.

\subsection{The twisted Dirac operator}
\label{main:subsec:flag-twisted-Dirac}

We use the Clifford conventions of Appendix~\ref{app:sec:clifford} and
describe spinors as equivariant functions on
${\rm SU}(3)\times S^1\times(\ell,\infty)$, the circle being
parametrised by $\phi$.  Let $X^1,\ldots,X^8$ be the right-invariant
vector fields on ${\rm SU}(3)$ dual to
$\mu_1,\mu_2,\nu_1,\nu_2,\Sigma_1,\Sigma_2,\lambda,Q$, in the ordering
of Appendix~\ref{app:sec:su3}, so that $X^1,\dots,X^6$ are expressed
through the root operators \eqref{app:eq:su3-root-operators}.  The
frame dual to \eqref{main:eq:flag-eight-frame} is
\begin{equation}
 \mathcal E_{1,2}=\frac{1}{2R}X^{1,2},\qquad
 \mathcal E_{3,\dots,6}=\frac{1}{\sqrt2R}X^{3,\dots,6},\qquad
 \mathcal E_7=\frac{2}{fR}\partial_\phi,\qquad
 \mathcal E_8=\frac{f}{2}\partial_R .
 \label{main:eq:flag-dual-orthonormal-frame}
\end{equation}
The radial, circle and twisting terms of the Dirac operator are those
of every Calabi canonical bundle of complex dimension four
\cite[Section~2.5]{KrasnovCP1CP2}.  The horizontal components of the
base connection \eqref{main:eq:flag-base-connection} contribute in
addition the algebraic term
\begin{equation}
 \mathcal C_F
 =\frac{1}{2R}\bigl(\Gamma^{135}+\Gamma^{245}-\Gamma^{146}+\Gamma^{236}\bigr).
 \label{main:eq:flag-horizontal-spin-term}
\end{equation}
The twisted Dirac operator is therefore
\begin{align}
 D^{(n)}={}&
 \frac{1}{2R}\bigl(X^1\Gamma^1+X^2\Gamma^2\bigr)
 +\frac{1}{\sqrt2R}\bigl(X^3\Gamma^3+X^4\Gamma^4+X^5\Gamma^5+X^6\Gamma^6\bigr)
 +\frac{2}{fR}\Gamma^7\partial_\phi
 +\frac{f}{2}\Gamma^8\partial_R
 \nonumber\\
 &+\Bigl(\frac{3f}{4R}+\frac{1}{fR}\Bigr)\Gamma^8
 +\frac{f}{4R}\bigl(\Gamma^{12}+\Gamma^{34}+\Gamma^{56}\bigr)\Gamma^7
 +2\im n\frac{\ell^6}{fR^7}\Gamma^7
 +\mathcal C_F .
 \label{main:eq:flag-horizontal-Dirac}
\end{align}
With $\mathcal T_F=L_1L_3L_5+L_2L_4L_5-L_1L_4L_6+L_2L_3L_6$, its chiral
parts are
\begin{equation}
\begin{aligned}
 D_\pm^{(n)}={}&
 \pm\frac{1}{2R}(X^1L_1+X^2L_2)
 \pm\frac{1}{\sqrt2R}(X^3L_3+X^4L_4+X^5L_5+X^6L_6)
 \pm\frac{2}{fR}L_7\partial_\phi
 +\frac{f}{2}\partial_R\\
 &+\Bigl(\frac{3f}{4R}+\frac{1}{fR}\Bigr)
 \mp\frac{f}{4R}(L_{12}+L_{34}+L_{56})L_7
 \pm2\im n\frac{\ell^6}{fR^7}L_7
 \mp\frac{1}{2R}\mathcal T_F .
\end{aligned}
\label{main:eq:flag-D-plus}
\end{equation}

\paragraph{Equivariance.}
The vector fields $X^7,X^8$ generate the isotropy ${\rm U}(1)^2$ of
$F_{1,2}$.  On ${\rm SU}(3)\times S^1$ this torus acts through the lifts
$X^7-\partial_\phi$ and $X^8-3\partial_\phi$, which annihilate $\eta$,
and the principal orbits of $K_F$ are the quotients by this action.
Since the lifts annihilate $\eta$, the twist does not enter their action on
spinors, which comes only from the $Q$ and $\lambda$ components of the
spin connection,
\[
 \tfrac14\omega^{AB}\Gamma^A\Gamma^B\big|_{Q,\lambda}
 =\frac{\lambda}{4}\bigl(\Gamma^{12}+2\Gamma^{34}-\Gamma^{56}\bigr)
 +\frac{3Q}{4}\bigl(\Gamma^{12}+\Gamma^{56}\bigr).
\]
The equivariance rule \eqref{eq:intro-finite-equivariance}, with
$\Gamma^{ij}\mapsto-L_{ij}$ in either chirality and Fourier modes
$\partial_\phi=\im m$ along the circle, gives
\begin{equation}
 (X^7-\im m)\psi=\tfrac14(L_{12}+2L_{34}-L_{56})\psi,
 \qquad
 (X^8-3\im m)\psi=\tfrac34(L_{12}+L_{56})\psi .
 \label{main:eq:flag-equivariance-Fourier}
\end{equation}
With the Cartan generators $H_1=\im X^7$, $H_2=\im X^8/\sqrt3$ and
\eqref{app:eq:su3-dynkin-cartan}, these conditions fix the Dynkin
weight carried by each component of \eqref{tcp:eq:spinor-parametrisation};
with $k=-2m$,
\begin{equation}
\renewcommand{\arraystretch}{1.2}
\begin{array}{c|cccc}
 &z,\ w&z_1,\ w_1&z_2,\ w_2&z_3,\ w_3\\ \hline
 E_+&(k+2,k-1)&(k-1,k+2)&(k,k)&(k-1,k-1)\\
 E_-&(k-2,k+1)&(k+1,k-2)&(k,k)&(k+1,k+1)
\end{array}
\label{main:eq:flag-component-weights}
\end{equation}
where the second row gives the weights of the tilded components.  These
are the same for both chiralities, since the equivariance conditions
involve only $L_{ij}$.

\paragraph{The global condition.}
The equivariance equations are local; one global condition remains.
In the convention $\nabla+\im A_n$ the change to the smooth gauge
\eqref{main:eq:flag-regular-gauge} acts by
$\psi_{\rm reg}=e^{\im n\phi_i}\psi_{\rm sing}$, and a smooth spinor is
antiperiodic in the rotating polar spin frame around a normal disc.
Hence
\begin{equation}\label{main:eq:flag-global-Fourier-lattice}
 m+n\in\Z+\tfrac12 ,
\end{equation}
so $m$ is half-integral for integral $n$ and integral for strictly
half-integral $n$.

\subsection{The radial equation and the $L^2$ conditions}
\label{main:subsec:flag-radial}

All separated radial equations below are of the form
$\mathcal D_{(A,B,C)}u=0$, with
\begin{equation}
 \mathcal D_{(A,B,C)}
 =\frac12\Bigl[f\partial_R+\frac1{fR}\Bigl(A+B\frac{\ell^6}{R^6}
   +C\frac{\ell^8}{R^8}\Bigr)\Bigr]
 \label{main:eq:flag-radial-operator}
\end{equation}
as in \cite[Section~3.5]{KrasnovCP1CP2}.  The solution is
\begin{equation}
 u(R)=\Bigl(\frac{\ell}{R}\Bigr)^A
 \Bigl(1-\frac{\ell^8}{R^8}\Bigr)^{-(A+C)/8}
 \Bigl(\frac{1+\ell^2/R^2}{1-\ell^2/R^2}\Bigr)^{B/8}
 \exp\Bigl[-\frac B4\arctan\Bigl(\frac{\ell^2}{R^2}\Bigr)\Bigr],
 \label{main:eq:flag-radial-solution}
\end{equation}
which behaves as $R^{-A}$ at infinity and as $(R-\ell)^{-(A+B+C)/8}$ at
the bolt.  The volume form is proportional to $R^7dR$ times the volume
form of the principal orbit, so $u$ is square integrable if and only if
\begin{equation}
 A>4,\qquad A+B+C<4 .
 \label{main:eq:flag-L2-conditions}
\end{equation}
For the measure $R^7dR$, minus the formal adjoint of
$\mathcal D_{(A,B,C)}$ is $\mathcal D_{(7-A,-B,-3-C)}$.

\section{Dirac zero modes on $K_{F_{1,2}}$}
\label{main:sec:flag-positive-chirality}

In this section we determine the $L^2$ kernel of the twisted Dirac
operator of Section~\ref{main:subsec:flag-twisted-Dirac}.  As on
$T^*\CP^2$, the separated extremal-weight ansatz produces candidate
zero modes easily, and the work is to show that there are no others.
The structure of the argument is different, however.  There are no
parallel spinors to remove components, and the angular kernel of the
flag manifold is more complicated: three of the four components in
each $L_7$ eigenspace are coupled by the angular operators.  The
result is the following, which contains Theorem~\ref{thm:intro-flag}.

\begin{theorem}\label{main:thm:flag}
Let $n\in\frac12\Z$, and let $D^{(n)}_\pm$ be the chiral parts of the
Dirac operator of the Calabi metric on $K_{F_{1,2}}$ twisted by the
connection \eqref{main:eq:flag-twisted-derivative}.
\begin{enumerate}
\item $\ker_{L^2}D_-^{(n)}=0$.
\item Every $L^2$ zero mode of $D_+^{(n)}$ has a single non-zero
  component, $z_3$ if $n>0$ and $\tz_3$ if $n<0$.  As a representation
  of ${\rm SU}(3)$,
  \begin{equation}\label{main:eq:flag-positive-kernel}
   \ker_{L^2}D_+^{(n)}\cong
   \bigoplus_{\substack{0\leq j<|n|\\ j-|n|\in\Z}}V_{(2j,2j)} .
  \end{equation}
  The mode in $V_{(2j,2j)}$ has Fourier mode $m=\mp(j+\frac12)$, its
  angular factor is a highest-weight (for $z_3$) or lowest-weight (for
  $\tz_3$) vector, and its radial profile is
  \eqref{main:eq:flag-radial-solution} with
  $(A,B,C)=(7+4j,\mp4n,-3)$.  It vanishes at the bolt to order
  $|n|-j-1$ in the distance from the bolt.
\item Consequently
  \begin{equation}\label{main:eq:flag-positive-zero-mode-count}
   \dim\ker_{L^2}D_+^{(n)}=
   \begin{cases}
    n^2(2n^2-1),&n\in\Z,\\[1mm]
    2\bigl(n^2-\tfrac14\bigr)^2,&n\in\Z+\tfrac12.
   \end{cases}
  \end{equation}
\end{enumerate}
\end{theorem}

The proof has three steps.  First, a weighted square of each chiral
operator shows that the radial and angular equations separate, i.e.\
that every zero mode is annihilated separately by the radial blocks
and by the angular blocks of the Dirac operator
(Section~\ref{main:subsec:flag-positive-termwise}).  Second, the
angular blocks have no kernel on the three coupled components of each
$L_7$ eigenspace (Section~\ref{app:sec:flag-angular-kernel}).  Third,
the remaining components $z_3,\tz_3$ (or $w_3,\tw_3$) are analysed by
extremal weights (Section~\ref{main:subsec:flag-positive-sector-analysis}).
The equations are written in
Section~\ref{main:subsec:flag-positive-equivariance}.

\subsection{The chiral equations}
\label{main:subsec:flag-positive-equivariance}

We use the $L_7$ eigenspaces $E_\pm$ and the component functions of
Section~\ref{tcp:subsec:chiral-equations}: $z,\ldots,\tz_3$ for a
positive-chirality spinor $\psi$, $w,\ldots,\tw_3$ for a
negative-chirality spinor $\phi$, collected in the columns
$\mathbf z,\widetilde{\mathbf z},\mathbf w,\widetilde{\mathbf w}$.  The
entries of $D_\pm^{(n)}$ arise from \eqref{main:eq:flag-D-plus} as
follows.  The radial derivative appears as $\frac f2\partial_R$.  The
Fourier mode enters through $\frac{2}{fR}L_7\partial_\phi$, which on
$E_\pm$ equals $\mp\frac{2m}{fR}$, and the twist through
$2\im n\frac{\ell^6}{fR^7}L_7$, which on $E_\pm$ equals
$\mp\frac{2n\ell^6}{fR^7}$.  Together with the constant terms of the
spin connection, these act diagonally on the components and combine
into the radial operators $\mathcal D_{(A,B,C)}$ of
\eqref{main:eq:flag-radial-operator}, with $\mp4m$ in $A$ and $B=\mp4n$.
The vector fields $X^1,\dots,X^6$, i.e.\ the root operators, appear
divided by $2R$ and $\sqrt2R$ and exchange $E_+$ and $E_-$, as does the
cubic term $\mathcal T_F$, which produces an algebraic coupling between
$z_2$ and $\tz_2$.

\paragraph{Positive chirality.}
The equation $D_+^{(n)}\psi=0$ reads
\begin{equation}\label{main:eq:flag-Dplus-block}
 \begin{pmatrix}
  \mathbf R_F&R^{-1}\widetilde{\mathbf A}_F\\
  R^{-1}\mathbf A_F&\widetilde{\mathbf R}_F
 \end{pmatrix}
 \begin{pmatrix}\mathbf z\\ \widetilde{\mathbf z}\end{pmatrix}=0,
\end{equation}
where the upper and lower rows are the $E_+$ and $E_-$ components of
$D_+^{(n)}\psi$.  The radial blocks are
\begin{align}
 \mathbf R_F&=\operatorname{diag}\bigl(
 \mathcal D_{(3-4m,-4n,-1)},\mathcal D_{(3-4m,-4n,-1)},
 \mathcal D_{(3-4m,-4n,-1)},\mathcal D_{(5-4m,-4n,-3)}\bigr),\nonumber\\
 \widetilde{\mathbf R}_F&=\operatorname{diag}\bigl(
 \mathcal D_{(3+4m,4n,-1)},\mathcal D_{(3+4m,4n,-1)},
 \mathcal D_{(3+4m,4n,-1)},\mathcal D_{(5+4m,4n,-3)}\bigr),
 \label{main:eq:flag-Dplus-radial-blocks}
\end{align}
and the angular blocks are
\begin{align}
 \widetilde{\mathbf A}_F&=
 \begin{pmatrix}
 0&F_{12}/2&F_1/\sqrt2&-E_2/\sqrt2\\
 -F_{12}/2&0&\im F_2/\sqrt2&\im E_1/\sqrt2\\
 -F_1/\sqrt2&-\im F_2/\sqrt2&2\im&-\im E_{12}/2\\
 E_2/\sqrt2&-\im E_1/\sqrt2&\im E_{12}/2&0
 \end{pmatrix},\nonumber\\[2mm]
 \mathbf A_F&=
 \begin{pmatrix}
 0&-E_{12}/2&-E_1/\sqrt2&F_2/\sqrt2\\
 E_{12}/2&0&\im E_2/\sqrt2&\im F_1/\sqrt2\\
 E_1/\sqrt2&-\im E_2/\sqrt2&-2\im&-\im F_{12}/2\\
 -F_2/\sqrt2&-\im F_1/\sqrt2&\im F_{12}/2&0
 \end{pmatrix},
 \label{main:eq:flag-angular-blocks}
\end{align}
with $\widetilde{\mathbf A}_F=\mathbf A_F^\dagger$.  The entries $\pm2\im$
come from $\mathcal T_F$.

\paragraph{Negative chirality.}
Since $D_-^{(n)}=-(D_+^{(n)})^\dagger$, the equation $D_-^{(n)}\phi=0$
reads
\begin{equation}\label{main:eq:flag-Dminus-block}
 \begin{pmatrix}
  \mathbf S_F&-R^{-1}\widetilde{\mathbf A}_F\\
  -R^{-1}\mathbf A_F&\widetilde{\mathbf S}_F
 \end{pmatrix}
 \begin{pmatrix}\mathbf w\\ \widetilde{\mathbf w}\end{pmatrix}=0,
\end{equation}
with the same angular blocks, and radial blocks obtained from
\eqref{main:eq:flag-Dplus-radial-blocks} by the adjoint rule of
Section~\ref{main:subsec:flag-radial}:
\begin{align}
 \mathbf S_F&=\operatorname{diag}\bigl(
 \mathcal D_{(4+4m,4n,-2)},\mathcal D_{(4+4m,4n,-2)},
 \mathcal D_{(4+4m,4n,-2)},\mathcal D_{(2+4m,4n,0)}\bigr),\nonumber\\
 \widetilde{\mathbf S}_F&=\operatorname{diag}\bigl(
 \mathcal D_{(4-4m,-4n,-2)},\mathcal D_{(4-4m,-4n,-2)},
 \mathcal D_{(4-4m,-4n,-2)},\mathcal D_{(2-4m,-4n,0)}\bigr).
 \label{main:eq:flag-Dminus-radial-blocks}
\end{align}

\paragraph{Internal and edge couplings.}
The fourth components $z_3,\tz_3$ (and $w_3,\tw_3$) play a special role
below, and we split the angular blocks accordingly,
\begin{equation}\label{main:eq:flag-angular-split}
 \mathbf A_F=\mathbf A_{F,0}+\mathbf A_{F,{\rm e}},
 \qquad
 \mathbf A_{F,0}=
 \begin{pmatrix}
 0&-E_{12}/2&-E_1/\sqrt2&0\\
 E_{12}/2&0&\im E_2/\sqrt2&0\\
 E_1/\sqrt2&-\im E_2/\sqrt2&-2\im&0\\
 0&0&0&0
 \end{pmatrix}.
\end{equation}
The \emph{internal} part $\mathbf A_{F,0}$ couples the first three
components among themselves; the \emph{edge} part $\mathbf A_{F,{\rm e}}$
contains exactly the entries joining a fourth component to one of the
first three.

\subsection{Separation of radial and angular equations}
\label{main:subsec:flag-positive-termwise}

\begin{proposition}\label{main:prop:flag-separation}
Every $L^2$ zero mode of $D_+^{(n)}$ satisfies
\begin{equation}\label{main:eq:flag-positive-radial-angular-separation}
 \mathbf R_F\mathbf z=0,\qquad \mathbf A_F\mathbf z=0,\qquad
 \widetilde{\mathbf R}_F\widetilde{\mathbf z}=0,\qquad
 \mathbf A_F^\dagger\widetilde{\mathbf z}=0,
\end{equation}
and every $L^2$ zero mode of $D_-^{(n)}$ satisfies
\begin{equation}\label{main:eq:flag-negative-radial-angular-separation}
 \mathbf S_F\mathbf w=0,\qquad \mathbf A_F\mathbf w=0,\qquad
 \widetilde{\mathbf S}_F\widetilde{\mathbf w}=0,\qquad
 \mathbf A_F^\dagger\widetilde{\mathbf w}=0.
\end{equation}
\end{proposition}

The idea is the one used throughout: square the Dirac operator and
integrate by parts to obtain a sum of non-negative terms.  The obstacle
is the off-diagonal blocks of the square, which couple components
through first-order radial operators and have no sign.  The structure
of the radial blocks makes this tractable.  In each of
$\mathbf R_F,\widetilde{\mathbf R}_F,\mathbf S_F,\widetilde{\mathbf S}_F$ the
first three entries coincide, and the fourth differs.  As a result,
the off-diagonal blocks of the square contain either only the edge
couplings or only the internal ones, depending on whether one adds a
multiple of the first-order operator.  This is the same two-stage
mechanism as for $\CP^1\times\CP^2$ \cite[Sections~4.3--4.4]{KrasnovCP1CP2},
whose radial blocks are identical; only the angular blocks are new.
We write $\langle\cdot,\cdot\rangle_7$ for the $L^2$ inner product with
the Riemannian measure, $R^7dR$ in the radial direction, and
$\langle\cdot,\cdot\rangle_9$ for the auxiliary inner product with
$R^9dR$; $\dagger_7,\dagger_9$ denote the corresponding adjoints.

\paragraph{Two forms of the square.}
Multiplying \eqref{main:eq:flag-Dplus-block} and
\eqref{main:eq:flag-Dminus-block}, the diagonal blocks of $D_-D_+$
are $\mathbf S_F\mathbf R_F-R^{-2}\mathbf A_F^\dagger\mathbf A_F$ and
$\widetilde{\mathbf S}_F\widetilde{\mathbf R}_F
-R^{-2}\mathbf A_F\mathbf A_F^\dagger$, and the off-diagonal blocks are
$\mathbf S_F(R^{-1}\widetilde{\mathbf A}_F)-R^{-1}\widetilde{\mathbf A}_F
\widetilde{\mathbf R}_F$ and its partner.  Its $(i,j)$ entry is the corresponding entry of
$\widetilde{\mathbf A}_F$ times
\[
 S_iR^{-1}-R^{-1}\widetilde R_j
 =R^{-1}\Bigl(S_i-\widetilde R_j-\frac{f}{2R}\Bigr),
\]
where $S_i,\widetilde R_j$ are the diagonal entries of
$\mathbf S_F,\widetilde{\mathbf R}_F$ and we used
$\frac f2\partial_R(R^{-1}u)=R^{-1}\frac f2\partial_Ru-\frac f{2R^2}u$.  By
\eqref{main:eq:flag-radial-operator}, $S_i-\widetilde R_j$ is the
multiplication operator $\frac1{2fR}\bigl(\Delta A+\Delta B\,\ell^6/R^6
+\Delta C\,\ell^8/R^8\bigr)$, where $\Delta$ denotes the difference of the
labels in \eqref{main:eq:flag-Dplus-radial-blocks} and
\eqref{main:eq:flag-Dminus-radial-blocks}.  If $i$ and $j$ are both
among the first three components, $(\Delta A,\Delta B,\Delta C)=(1,0,-1)$,
so $S_i-\widetilde R_j=\frac{f^2}{2fR}=\frac f{2R}$ and the entry
vanishes.  If exactly one of them is the fourth component,
$(\Delta A,\Delta B,\Delta C)=(-1,0,1)$, and the entry is
$-\frac f{R^2}$ times the angular entry.  (Both indices equal to four
does not occur, since the $(4,4)$ entry of $\widetilde{\mathbf A}_F$
vanishes.)  Hence
\begin{equation}\label{main:eq:flag-DminusDplus-offdiagonal}
 (D_-D_+)_{12}=-\frac f{R^2}\widetilde{\mathbf A}_{F,{\rm e}},
 \qquad
 (D_-D_+)_{21}=-\frac f{R^2}\mathbf A_{F,{\rm e}},
\end{equation}
so the plain square contains only edge couplings.  Adding $(f/R)D_+$,
which vanishes on a zero mode, removes them and leaves the internal
ones:
\begin{equation}\label{main:eq:flag-positive-modified-product}
 \Bigl(D_-+\frac fR\Bigr)D_+=
 \begin{pmatrix}
 -\mathbf R_F^{\dagger_9}\mathbf R_F-R^{-2}\mathbf A_F^\dagger\mathbf A_F&
 fR^{-2}\widetilde{\mathbf A}_{F,0}\\
 fR^{-2}\mathbf A_{F,0}&
 -\widetilde{\mathbf R}_F^{\dagger_9}\widetilde{\mathbf R}_F
 -R^{-2}\mathbf A_F\mathbf A_F^\dagger
 \end{pmatrix},
\end{equation}
where we used $-\mathbf R_F^{\dagger_9}=\mathbf S_F+f/R$, and similarly
for the tilded block: adding $f/R$ to $\mathbf S_F$ is the same as
changing the measure from $R^7dR$ to $R^9dR$ in the adjoint.  For
negative chirality the same computation, with the roles of
$\mathbf R_F$ and $\mathbf S_F$ exchanged, reverses the roles:
\begin{equation}\label{main:eq:flag-negative-offdiagonal-product}
 (D_+D_-)_{12}=\frac f{R^2}\mathbf A_{F,0}^\dagger,
 \qquad
 (D_+D_-)_{21}=\frac f{R^2}\mathbf A_{F,0},
\end{equation}
so the plain square $D_+D_-$ contains only internal couplings, and
\begin{equation}\label{main:eq:flag-negative-modified-product}
 \Bigl(D_++\frac fR\Bigr)D_-=
 \begin{pmatrix}
 -\mathbf S_F^{\dagger_9}\mathbf S_F-R^{-2}\mathbf A_F^\dagger\mathbf A_F&
 -fR^{-2}\mathbf A_{F,{\rm e}}^\dagger\\
 -fR^{-2}\mathbf A_{F,{\rm e}}&
 -\widetilde{\mathbf S}_F^{\dagger_9}\widetilde{\mathbf S}_F
 -R^{-2}\mathbf A_F\mathbf A_F^\dagger
 \end{pmatrix}
\end{equation}
contains only edge couplings.  Here $-\mathbf S_F^{\dagger_9}=\mathbf R_F+f/R$.

\paragraph{Step 1: the fourth components.}
Use the form of the square that has only internal couplings: the
modified product \eqref{main:eq:flag-positive-modified-product} for
$D_+$, and the plain product $D_+D_-$ for $D_-$.  The internal
matrices have vanishing fourth rows and columns, and the fourth rows
and columns of the angular squares are diagonal (see
\eqref{app:eq:flag-AdaggerA-explicit} below),
\begin{equation}
 (\mathbf A_F^\dagger\mathbf A_F)_{44}
 =\tfrac12E_1F_1+\tfrac12E_2F_2+\tfrac14E_{12}F_{12},
 \qquad
 (\mathbf A_F\mathbf A_F^\dagger)_{44}
 =\tfrac12F_1E_1+\tfrac12F_2E_2+\tfrac14F_{12}E_{12}.
 \label{main:eq:flag-fourth-angular-diagonal}
\end{equation}
So the fourth-component rows are closed equations for $z_3$ and $\tz_3$
alone.  Pairing them with $z_3$ and $\tz_3$ and integrating by parts
gives a sum of squares; for $D_+$, for example,
\[
 0=\|\mathbf R_{F,z_3}z_3\|_9^2+\tfrac12\|R^{-1}F_1z_3\|_9^2
 +\tfrac12\|R^{-1}F_2z_3\|_9^2+\tfrac14\|R^{-1}F_{12}z_3\|_9^2 ,
\]
where $\mathbf R_{F,z_3}$ is the fourth diagonal entry of $\mathbf R_F$.
Hence
\begin{equation}\label{main:eq:flag-fourth-termwise}
 \mathbf R_{F,z_3}z_3=F_1z_3=F_2z_3=F_{12}z_3=0,\qquad
 \widetilde{\mathbf R}_{F,\tz_3}\tz_3=E_1\tz_3=E_2\tz_3=E_{12}\tz_3=0,
\end{equation}
and the same with $\mathbf S_F$ and $w_3,\tw_3$ for negative chirality.

\paragraph{Step 2: the full identity.}
Now use the other form of the square, which has only edge couplings:
the plain product for $D_+$, with
$-\langle\Psi,D_-D_+\Psi\rangle_7=\|D_+\Psi\|_7^2=0$, and the modified
product \eqref{main:eq:flag-negative-modified-product} for $D_-$.  Every
edge term pairs a fourth component with a root operator applied to one
of the first three, or vice versa, and after angular integration by
parts it contains $F_\alpha z_3$ or $E_\alpha\tz_3$, which vanish by
Step~1.  For instance
$\langle z_3,E_1\tz_1\rangle=\langle F_1z_3,\tz_1\rangle=0$.  What remains
is a sum of squares,
\begin{equation}\label{main:eq:flag-positive-separated-identity}
 0=\|\mathbf R_F\mathbf z\|_7^2+\|R^{-1}\mathbf A_F\mathbf z\|_7^2
 +\|\widetilde{\mathbf R}_F\widetilde{\mathbf z}\|_7^2
 +\|R^{-1}\mathbf A_F^\dagger\widetilde{\mathbf z}\|_7^2
\end{equation}
for $D_+$, and the same with $\mathbf S_F$, $\mathbf w$ and
$\langle\cdot,\cdot\rangle_9$ for $D_-$.  This proves
Proposition~\ref{main:prop:flag-separation}.

\paragraph{Integration by parts.}
In Step~1 for $D_+$ and Step~2 for $D_-$ we integrated by parts in the
auxiliary measure $R^9dR$, for which square integrability of the zero
mode is not obviously enough.  This is justified by the localisation
lemma \cite[Lemma~4.1]{KrasnovCP1CP2}, which uses only the form of the
radial operators: for a radial cutoff $\chi_T$ the error term is
bounded by $\int_T^{2T}R^7|u|^2dR$, which tends to zero, and there is
no boundary term at the bolt because the radial Green formula carries
the factor $f$.

\subsection{The angular kernel}
\label{app:sec:flag-angular-kernel}

By Proposition~\ref{main:prop:flag-separation}, a zero mode of either
chirality satisfies $\mathbf A_F\mathbf y=0$ for its untilded column and
$\mathbf A_F^\dagger\widetilde{\mathbf y}=0$ for its tilded one.  The
fourth component decouples in these equations, and by Step~1 it is an
extremal-weight vector.  We now show that the coupled first three
components vanish.

\begin{lemma}\label{main:lem:flag-angular-kernel}
Let $\mathbf y=(y_0,y_1,y_2,y_3)^T$ have the weights
\eqref{main:eq:flag-component-weights}.  If $\mathbf A_F\mathbf y=0$, then
$y_0=y_1=y_2=0$ and $F_1y_3=F_2y_3=F_{12}y_3=0$.  If
$\mathbf A_F^\dagger\widetilde{\mathbf y}=0$, then
$\tilde y_0=\tilde y_1=\tilde y_2=0$ and
$E_1\tilde y_3=E_2\tilde y_3=E_{12}\tilde y_3=0$.
\end{lemma}

\begin{proof}
All inner products here are angular.  Using the commutators of
Appendix~\ref{app:sec:su3}, direct multiplication of
\eqref{main:eq:flag-angular-blocks} gives
\begin{equation}\label{app:eq:flag-AdaggerA-explicit}
 \mathbf A_F^\dagger\mathbf A_F=
 \begin{pmatrix}
 \Omega_0&0&-\im F_1/\sqrt2&0\\
 0&\Omega_1&F_2/\sqrt2&0\\
 \im E_1/\sqrt2&E_2/\sqrt2&\Omega_2&0\\
 0&0&0&\Omega_3
 \end{pmatrix},
\end{equation}
with
\begin{equation}
\begin{aligned}
 \Omega_0&=\tfrac14F_{12}E_{12}+\tfrac12F_1E_1+\tfrac12E_2F_2,&
 \Omega_1&=\tfrac14F_{12}E_{12}+\tfrac12F_2E_2+\tfrac12E_1F_1,\\
 \Omega_2&=\tfrac12F_1E_1+\tfrac12F_2E_2+\tfrac14E_{12}F_{12}+4,&
 \Omega_3&=\tfrac12E_1F_1+\tfrac12E_2F_2+\tfrac14E_{12}F_{12}.
\end{aligned}
\label{app:eq:flag-angular-diagonal-operators}
\end{equation}
For example,
$(\mathbf A_F^\dagger\mathbf A_F)_{02}=\frac{\im}{2\sqrt2}[F_{12},E_2]
-\frac{2\im}{\sqrt2}F_1=-\frac{\im}{\sqrt2}F_1$, while the entries
joining the fourth component to the others cancel, e.g.\
$(\mathbf A_F^\dagger\mathbf A_F)_{23}=\frac12(F_2F_1-F_1F_2)+F_{12}=0$.
The fourth component therefore decouples, and $\Omega_3y_3=0$ gives
$F_1y_3=F_2y_3=F_{12}y_3=0$.

The first three components are coupled by the two off-diagonal
entries.  These can be absorbed by completing two squares; the
constant $4$ in $\Omega_2$ is large enough to pay for both.  For
$\mathbf y'=(y_0,y_1,y_2,0)^T$,
\begin{align}
 \|\mathbf A_F\mathbf y'\|^2={}&
 \Bigl\|\frac{E_1y_0}{\sqrt2}-\im y_2\Bigr\|^2
 +\Bigl\|\frac{E_2y_1}{\sqrt2}+y_2\Bigr\|^2+2\|y_2\|^2\nonumber\\
 &+\frac14\|E_{12}y_0\|^2+\frac12\|F_2y_0\|^2
 +\frac14\|E_{12}y_1\|^2+\frac12\|F_1y_1\|^2\nonumber\\
 &+\frac12\|E_1y_2\|^2+\frac12\|E_2y_2\|^2+\frac14\|F_{12}y_2\|^2 .
 \label{main:eq:flag-angular-completed-squares}
\end{align}
The two completed squares reproduce the off-diagonal entries of
\eqref{app:eq:flag-AdaggerA-explicit} and use $2\|y_2\|^2$ of the
$4\|y_2\|^2$ in $\Omega_2$.  So $\mathbf A_F\mathbf y=0$ gives
\begin{equation}\label{main:eq:flag-coupled-annihilation}
 y_2=0,\qquad E_1y_0=E_{12}y_0=F_2y_0=0,\qquad E_2y_1=E_{12}y_1=F_1y_1=0.
\end{equation}
These annihilation conditions are incompatible with the weights.  For
a vector $f$ of weight $(u,v)$ the simple-root commutators give
\begin{equation}
 4u\|f\|^2=\|E_1f\|^2-\|F_1f\|^2,
 \qquad
 4v\|f\|^2=\|E_2f\|^2-\|F_2f\|^2 .
 \label{main:eq:flag-simple-root-norm-identities}
\end{equation}
By \eqref{main:eq:flag-component-weights}, $y_0$ has weight $(k+2,k-1)$.
Then $E_1y_0=0$ requires $k+2\leq0$, while $F_2y_0=0$ requires $k-1\geq0$;
so $y_0=0$.  Similarly $y_1$ has weight $(k-1,k+2)$, and $F_1y_1=0$,
$E_2y_1=0$ require $k-1\geq0$ and $k+2\leq0$; so $y_1=0$.

For the tilded column, complex conjugation reduces to the case just
treated.  The invariant vector fields are real, so conjugation sends
$F_\alpha$ to $-E_\alpha$; by \eqref{main:eq:flag-angular-blocks} it
sends $\mathbf A_F$ to $\mathbf A_F^\dagger$, and it maps the tilded
weights in \eqref{main:eq:flag-component-weights} to the untilded ones
with $k\mapsto-k$.  Since the argument above holds for every $k$, it
applies.
\end{proof}

\subsection{Sector analysis}
\label{main:subsec:flag-positive-sector-analysis}

By Proposition~\ref{main:prop:flag-separation} and
Lemma~\ref{main:lem:flag-angular-kernel}, a zero mode of either
chirality has only its fourth components, which are extremal-weight
vectors satisfying the radial equations.  For a highest-weight vector
in $V_{(p,q)}$ the weight is $(p,q)$, and for a lowest-weight vector it
is $(-q,-p)$, so \eqref{main:eq:flag-component-weights} fixes the
representation.  The radial label $A$ and the test
\eqref{main:eq:flag-L2-conditions} decide square integrability.  The
four sectors are:
\begin{equation}\label{main:eq:flag-sector-table}
\renewcommand{\arraystretch}{1.3}
\begin{array}{c|c|c|c|c}
 \text{sector}&(p,q)&(A,B,C)&\text{at infinity}&\text{at the bolt}\\ \hline
 z_3&(-1-2m,-1-2m)&(5-4m,-4n,-3)&m<\frac14&m>-n-\frac12\\
 \tz_3&(2m-1,2m-1)&(5+4m,4n,-3)&m>-\frac14&m<\frac12-n\\
 w_3&(-1-2m,-1-2m)&(2+4m,4n,0)&m>\frac12&\\
 \tw_3&(2m-1,2m-1)&(2-4m,-4n,0)&m<-\frac12&
\end{array}
\end{equation}
In the negative-chirality sectors $w_3$ and $\tw_3$, the condition at
infinity contradicts $p\geq0$ (which needs $m\leq-\frac12$ for $w_3$
and $m\geq\frac12$ for $\tw_3$).  So these sectors are empty, which
proves part~1 of Theorem~\ref{main:thm:flag}.

In the $z_3$ sector put $j=-m-\frac12$, so that $(p,q)=(2j,2j)$ with
$j\geq0$.  The condition at infinity then holds automatically, the bolt
condition becomes $j<n$, and the global condition
\eqref{main:eq:flag-global-Fourier-lattice} becomes $j-n\in\Z$.  In the
$\tz_3$ sector put $j=m-\frac12$; then $(p,q)=(2j,2j)$, the bolt
condition is $j<-n$ and the global condition is $j+n\in\Z$.  In both
cases $A=7+4j>4$.  Conversely, a spinor whose only non-zero component is
such a $z_3$ (or $\tz_3$) solves all eight equations
\eqref{main:eq:flag-Dplus-block}, since the entries of its column in
$\mathbf A_F$ (or $\widetilde{\mathbf A}_F$) are root operators that
annihilate it.  This proves part~2, apart from smoothness.

\paragraph{Smoothness.}
The modes are smooth at the bolt, not merely square integrable.  Near
the bolt the radial solution behaves as
\begin{equation}\label{main:eq:flag-smooth-radial-order}
 u(R)\sim(R-\ell)^{(|n|-j-1)/2}\sim\rho^d,
 \qquad d=|n|-j-1\in\Z_{\geq0},
\end{equation}
with $\rho$ the distance from the bolt.  In the regular gauge the Fourier
exponent is $m+n=\pm(d+\frac12)$, and passing from the polar spin frame
to a smooth Cartesian one removes the half-angle.  The normal
dependence is therefore $(x\pm\im y)^d\,b(x^2+y^2)$ with $b$ smooth, and
the angular extremal-weight sections supply the compatible base
transition functions.

\paragraph{Dimensions and examples.}
Since $\dim V_{(2j,2j)}=(2j+1)^3$, part~3 follows by summing odd cubes
for integral $n$ and even cubes for half-integral $n$; for example, if
$|n|=N+\frac12$ the sum is $\sum_{r=1}^N(2r)^3=2N^2(N+1)^2$.  The first
cases are
\begin{equation}\label{main:eq:flag-low-positive-examples}
\begin{array}{c|cccccc}
 |n|&0,\ \frac12&1&\frac32&2&\frac52&3\\ \hline
 \ker_{L^2}D_+^{(n)}&0&V_{(0,0)}&V_{(1,1)}&V_{(0,0)}\oplus V_{(2,2)}&
 V_{(1,1)}\oplus V_{(3,3)}&V_{(0,0)}\oplus V_{(2,2)}\oplus V_{(4,4)}\\
 \dim&0&1&8&28&72&153
\end{array}
\end{equation}
Integral twists give even diagonal Dynkin labels, and half-integral
twists odd ones.

\begin{remark}[Holomorphic interpretation]
The integer $d$ in \eqref{main:eq:flag-smooth-radial-order} is the
degree in the fibre coordinate of $K_F$, as in
Section~\ref{sec:intro-Dolbeault-spectra}.  Since
$L_n|_F=\mathcal O(-2n,-2n)$ and $K_F=\mathcal O(-2,-2)$, Serre duality
gives, for $n>0$,
\[
 H^{0,3}\bigl(F,L_n|_F\otimes K_F^{-d}\bigr)
 \cong H^0\bigl(F,\mathcal O(2n-2d-2,2n-2d-2)\bigr)^*
 \cong V_{(2j,2j)},\qquad j=n-d-1\geq0 ,
\]
and the space vanishes for $j<0$.  So the charge gap and the parity
condition are also conditions on holomorphic degree.
\end{remark}

\section*{Statement on the use of artificial intelligence}
\addcontentsline{toc}{section}{Statement on the use of artificial intelligence}

Artificial intelligence was used extensively in the preparation of this
paper.  The work grew out of notes written by the author on
$T^*\CP^2$, $K_{\CP^2\times\CP^1}$ and $K_{F_{1,2}}$, with calculations
done in Mathematica, which determined the $L^2$ zero modes under the
assumption that the separated ansatz is complete.  In the initial stages ChatGPT
(GPT-5.6 Sol) was used to combine these notes into a first draft, and
the first proofs of completeness were developed by the author in
collaboration with it, modelled on the proof for Eguchi--Hanson.  The
language model Claude Opus 5.5 (Anthropic) was used in the later
stages.  In particular, the argument based on the hyper-K\"ahler
geometry of $T^*\CP^2$, which shows that every zero mode is a singlet of
the ${\rm Sp}(1)$ generated by the K\"ahler forms and hence that there
are no zero modes of negative chirality (Appendix~\ref{tcp:app:hk}), was
found by Claude.  Claude also helped to restructure the completeness
proofs and did most of the writing of the final version.  The author
is responsible for all the content of the paper.

\appendix

\section{Clifford algebra and chirality conventions}
\label{app:sec:clifford}

We use the following representation of \(\operatorname{Cl}(8)\):
\begin{equation}
    \Gamma^8=
    \begin{pmatrix}
       0&\mathrm{Id}\\
       \mathrm{Id}&0
    \end{pmatrix},
    \qquad
    \Gamma^i=
    \begin{pmatrix}
       0&-L_i\\
       L_i&0
    \end{pmatrix},
    \qquad i=1,\ldots,7.
    \label{main:eq:common-gamma-matrices}
\end{equation}
The real antisymmetric \(8\times8\) matrices \(L_i\) are
\begin{equation}
\begin{aligned}
    L_1&=-E_{01}+E_{27}-E_{36}+E_{45},\\
    L_2&=-E_{02}-E_{17}+E_{35}+E_{46},\\
    L_3&=-E_{03}+E_{16}-E_{25}+E_{47},\\
    L_4&=-E_{04}-E_{15}-E_{26}-E_{37},\\
    L_5&=-E_{05}+E_{14}+E_{23}-E_{67},\\
    L_6&=-E_{06}-E_{13}+E_{24}+E_{57},\\
    L_7&=-E_{07}+E_{12}+E_{34}-E_{56}.
\end{aligned}
    \label{main:eq:common-L-matrices}
\end{equation}
Here \(E_{ij}\) are the standard generators of
\(\mathfrak{so}(8)\), with \(+1\) in row \(i\), column \(j\).
These matrices obey
\begin{equation}
    L_i^T=-L_i,
    \qquad
    L_i^2=-\mathrm{Id},
    \qquad
    L_iL_j+L_jL_i=0\quad(i\ne j).
\end{equation}
The twisted Dirac operator is off-diagonal with respect to
eight-dimensional chirality:
\begin{equation}
    D^{(n)}
      =\Gamma^A\left(
          \mathcal E_A
          +\frac14\omega(\mathcal E_A)^{BC}\Gamma^B\Gamma^C
          +\im A_n(\mathcal E_A)
        \right)
      =
      \begin{pmatrix}
          0&D_-^{(n)}\\
          D_+^{(n)}&0
      \end{pmatrix}.
    \label{main:eq:common-Dirac-definition}
\end{equation}
Here $A_n$ is a real one-form, so that $\im A_n$ is the unitary
twisting connection.  It is $A_n=n\Theta$ on $T^*\CP^2$
(Section~\ref{tcp:subsec:twist}, where $\mathcal A_n=\im A_n$) and
$A_n=n\ell^6R^{-6}\eta$ on $K_{F_{1,2}}$
(Section~\ref{main:subsec:flag-U1-twisting}).
Our ordering of the chiral spinor space is \(S_+\oplus S_-\).
Consequently,
\[
 D_+^{(n)}:S_+\longrightarrow S_-,
 \qquad
 D_-^{(n)}:S_-\longrightarrow S_+.
\]
Thus a positive-chirality zero mode means an element of
\(\ker D_+^{(n)}\), while a negative-chirality zero mode belongs to
\(\ker D_-^{(n)}\).

Each chiral spinor space is split into the eigenspaces $E_\pm$ of
$L_7$, and the spinor components $z,\dots,\tz_3$ and $w,\dots,\tw_3$
are defined by the parametrisation
\eqref{tcp:eq:spinor-parametrisation} of
Section~\ref{tcp:subsec:chiral-equations}.  In terms of these components
the diagonal Clifford generators act on the four independent
components in each eigenspace as follows.

\begin{align}
    L_{12}(z,z_1,z_2,z_3)
       &=\im(-z,-z_1,z_2,z_3),\nonumber\\
    L_{34}(z,z_1,z_2,z_3)
       &=\im(-z,z_1,-z_2,z_3),\nonumber\\
    L_{56}(z,z_1,z_2,z_3)
       &=\im(z,-z_1,-z_2,z_3),
    \label{main:eq:common-Lij-action-plus}\\
    L_{12}(\tilde z,\tilde z_1,\tilde z_2,\tilde z_3)
       &=\im(\tilde z,\tilde z_1,-\tilde z_2,-\tilde z_3),
       \nonumber\\
    L_{34}(\tilde z,\tilde z_1,\tilde z_2,\tilde z_3)
       &=\im(\tilde z,-\tilde z_1,\tilde z_2,-\tilde z_3),
       \nonumber\\
    L_{56}(\tilde z,\tilde z_1,\tilde z_2,\tilde z_3)
       &=\im(-\tilde z,\tilde z_1,\tilde z_2,-\tilde z_3).
    \label{main:eq:common-Lij-action-minus}
\end{align}
These conventions are used throughout the paper.

\section{$\operatorname{SU}(3)$ conventions and representation theory}
\label{app:sec:su3}

Let $Y=dg\,g^{-1}$ be the right-invariant Maurer--Cartan form on
$\operatorname{SU}(3)$.  We use the parametrisation
\begin{equation}\label{Y}
Y = \begin{pmatrix}
 \im \alpha_1 & \nu & \mu \\
 -\bar{\nu} & \im \alpha_2 & \Sigma \\
 -\bar{\mu} & -\bar{\Sigma} & -\im(\alpha_1+\alpha_2)
\end{pmatrix}.
\end{equation}
Writing $Q=\alpha_1+\alpha_2$ and $\lambda=\alpha_1-\alpha_2$, the
Maurer--Cartan equations $dY=Y\wedge Y$ are
\begin{equation}\label{MC-1}
\im\, d\lambda = -2\nu\wedge\bar\nu-\mu\wedge\bar\mu+\Sigma\wedge\bar\Sigma,
\qquad
d\nu=\im\lambda\wedge\nu-\mu\wedge\bar\Sigma,
\qquad
\im\, dQ=-\mu\wedge\bar\mu-\Sigma\wedge\bar\Sigma,
\end{equation}
and
\begin{equation}\label{MC-2}
d\mu=\frac{\im}{2}(3Q+\lambda)\wedge\mu+\nu\wedge\Sigma,
\qquad
d\Sigma=\frac{\im}{2}(3Q-\lambda)\wedge\Sigma-\bar\nu\wedge\mu .
\end{equation}
We write $\mu=\mu_1+\im\mu_2$, $\nu=\nu_1+\im\nu_2$ and
$\Sigma=\Sigma_1+\im\Sigma_2$.  For the fibration
${\rm SU}(3)\to\CP^2={\rm SU}(3)/{\rm U}(2)$ the forms
$\mu_{1,2},\nu_{1,2}$ are horizontal and $\Sigma_{1,2},\lambda,Q$
vertical, and the Fubini--Study metric and K\"ahler form are
\begin{equation}
 ds^2_{\CP^2}=|\mu|^2+|\nu|^2,
 \qquad
 \omega_{\CP^2}
   =2(\mu_1\wedge\mu_2+\nu_1\wedge\nu_2)
   =\frac12d(Q+\lambda),
 \qquad
 \Bigl[\frac{\omega_{\CP^2}}{2\pi}\Bigr]
   =c_1\bigl(\mathcal O(1)\bigr),
 \label{app:eq:cp2-Kahler-form}
\end{equation}
where $\mathcal O(1)$ is the hyperplane bundle.

\subsection{Dual vector fields}

We denote by $X^{1},\ldots,X^{8}$ the invariant vector fields dual to
$\mu_1,\mu_2,\nu_1,\nu_2,\Sigma_1,\Sigma_2,\lambda,Q$, respectively:
\begin{equation}
\begin{gathered}
X^1 \leftrightarrow \mu_1, \qquad X^2 \leftrightarrow \mu_2,
\qquad X^3 \leftrightarrow \nu_1, \qquad X^4 \leftrightarrow \nu_2, \\
X^5 \leftrightarrow \Sigma_1, \qquad X^6 \leftrightarrow \Sigma_2,
\qquad X^7 \leftrightarrow \lambda, \qquad X^8 \leftrightarrow Q.
\end{gathered}
\end{equation}

From \eqref{MC-1} and \eqref{MC-2}, taking the real and imaginary parts we get
\begin{equation}
\begin{gathered}
d\mu_1 = - \frac{3Q+\lambda}{2} \wedge \mu_2 + \nu_1 \wedge \Sigma_1 - \nu_2 \wedge \Sigma_2, \qquad
d\mu_2 =   \frac{3Q+\lambda}{2}   \wedge \mu_1 + \nu_1 \wedge \Sigma_2 + \nu_2 \wedge \Sigma_1, \\
d\nu_1 = -  \lambda \wedge \nu_2 - \mu_1 \wedge \Sigma_1 - \mu_2 \wedge \Sigma_2, \qquad
d\nu_2 =   \lambda \wedge \nu_1 + \mu_1 \wedge \Sigma_2 - \mu_2 \wedge \Sigma_1, \\
d\Sigma_1 = -  \frac{3Q-\lambda}{2} \wedge \Sigma_2 - \nu_1 \wedge \mu_1 - \nu_2 \wedge \mu_2, \qquad
d\Sigma_2 =   \frac{3Q-\lambda}{2}  \wedge \Sigma_1 - \nu_1 \wedge \mu_2 + \nu_2 \wedge \mu_1, \\
d\lambda = 4 \nu_1\wedge \nu_2 + 2 \mu_1\wedge \mu_2 - 2\Sigma_1\wedge \Sigma_2, \qquad dQ = 2 \mu_1\wedge \mu_2 + 2\Sigma_1\wedge \Sigma_2.
\end{gathered}
\end{equation}
The formula $d\theta(X,Y)=X(\theta(Y))-Y(\theta(X))-\theta([X,Y])$ then
gives the commutators of the dual vector fields, collected in
Table~\ref{tab:su3-vector-field-commutators}.

\begin{table}[H]
\centering
\small
\renewcommand{\arraystretch}{1.3}
$\begin{array}{c|ccccccc}
[X^a,X^b]&X^2&X^3&X^4&X^5&X^6&X^7&X^8\\ \hline
X^1&-2(X^7{+}X^8)&-X^5&X^6&X^3&-X^4&\tfrac{1}{2}X^2&\tfrac{3}{2}X^2\\
X^2&&-X^6&-X^5&X^4&X^3&-\tfrac{1}{2}X^1&-\tfrac{3}{2}X^1\\
X^3&&&-4X^7&-X^1&-X^2&X^4&0\\
X^4&&&&-X^2&X^1&-X^3&0\\
X^5&&&&&2(X^7{-}X^8)&-\tfrac{1}{2}X^6&\tfrac{3}{2}X^6\\
X^6&&&&&&\tfrac{1}{2}X^5&-\tfrac{3}{2}X^5\\
X^7&&&&&&&0\\
\end{array}$
\caption{Commutators $[X^a,X^b]$ of the invariant vector fields dual to
$\mu_1,\mu_2,\nu_1,\nu_2,\Sigma_1,\Sigma_2,\lambda,Q$, for $a<b$.}
\label{tab:su3-vector-field-commutators}
\end{table}

\subsection{Root operators}

We now change the basis to bring the Lie algebra into the standard
$\mathfrak{su}(3)$ form.  The Cartan generators are
\begin{equation}\label{cartan}
H_1:=\im X^7,
\qquad
H_2:=\frac{\im}{\sqrt3}X^8,
\end{equation}
normalised so that all roots have the same length, and the positive-
and negative-root operators are
\begin{equation}
\begin{aligned}
F_1&:=-X^3+\im X^4,&\qquad E_1&:=X^3+\im X^4,\\
F_2&:=-X^5+\im X^6,& E_2&:=X^5+\im X^6,\\
F_{12}&:=-X^1+\im X^2,& E_{12}&:=X^1+\im X^2.
\end{aligned}
\label{app:eq:su3-root-operators}
\end{equation}
Because the $X^a$ are anti-Hermitian, $F_A^\dagger=E_A$.  The subscripts
follow the Dirac-operator calculation: $F_1$ is built from the
horizontal pair $X^{3,4}$, and $F_2$ from the vertical pair $X^{5,6}$.
The commutators that follow from those of the $X^a$ are collected in
Table~\ref{tab:su3-commutators}.  In particular
$[H_i,F_\alpha]=\alpha_iF_\alpha$ with the positive roots
\begin{equation}\label{roots}
\alpha_1 = (1,0), \qquad \alpha_2=\Bigl(-\frac{1}{2}, \frac{\sqrt{3}}{2}\Bigr), \qquad
\alpha_{12}=\alpha_1+\alpha_2 = \Bigl(\frac{1}{2}, \frac{\sqrt{3}}{2}\Bigr)
\end{equation}
of the hexagonal $A_2$ root system, carried by $F_1$, $F_2$ and $F_{12}$;
$E_\alpha$ carries $-\alpha$.

\begin{table}[H]
\centering
\renewcommand{\arraystretch}{1.3}
\begin{tabular}{c|ccc}
$[F_A,E_B]$ & $E_1$ & $E_2$ & $E_{12}$\\ \hline
$F_1$ & $8H_1$ & $0$ & $-2E_2$\\
$F_2$ & $0$ & $-4H_1+4\sqrt3H_2$ & $2E_1$\\
$F_{12}$ & $-2F_2$ & $2F_1$ & $4H_1+4\sqrt3H_2$
\end{tabular}
\qquad
\begin{tabular}{c|cc}
$F_A$ & $[H_1,F_A]$ & $[H_2,F_A]$\\ \hline
$F_1$ & $F_1$ & $0$\\
$F_2$ & $-\frac12F_2$ & $\frac{\sqrt3}2F_2$\\
$F_{12}$ & $\frac12F_{12}$ & $\frac{\sqrt3}2F_{12}$
\end{tabular}
\caption{Commutators of the root operators of $\mathfrak{su}(3)$ in the
normalisation \eqref{cartan}--\eqref{app:eq:su3-root-operators}, which is
the one used in the Dirac-operator calculations.  In addition
$[F_1,F_2]=2F_{12}$ and $[F_1,F_{12}]=[F_2,F_{12}]=0$.  The commutators
among the $E_A$ follow by Hermitian conjugation:
$[E_1,E_2]=-2E_{12}$, $[E_1,E_{12}]=[E_2,E_{12}]=0$, and
$[H_i,E_\alpha]=-\alpha_iE_\alpha$.}
\label{tab:su3-commutators}
\end{table}

\subsection{Weights}

A state $f$ with $H_1f=h_1f$, $H_2f=h_2f$ has weight $(h_1,h_2)$ in the
orthonormal Cartan basis; $F_\alpha$ adds the root $\alpha$ to the weight
and $E_\alpha$ subtracts it.  We label
weights by their Dynkin labels $(u,v)$ with respect to the fundamental
weights $\omega_1=(\frac12,\frac1{2\sqrt3})$ and
$\omega_2=(0,\frac1{\sqrt3})$, so that the Cartan eigenvalues are
\begin{equation}
h_1=\frac u2,
\qquad
h_2=\frac{u+2v}{2\sqrt3},
\label{app:eq:su3-dynkin-cartan}
\end{equation}
and the raising operators act as
\begin{equation}
F_1:(u,v)\mapsto (u+2, v-1), \qquad F_2: (u,v)\mapsto (u-1, v+2), \qquad
F_{12} :(u,v) \mapsto (u+1, v+1).
\end{equation}
The irreducible representation $V_{(p,q)}$ has highest weight $(p,q)$,
$p,q\geq0$; its highest-weight vector is annihilated by
$F_1,F_2,F_{12}$, and the representation is generated from it by
$E_1,E_2,E_{12}$.  Thus $V_{(1,0)}=\mathbf3$ and $V_{(0,1)}=\overline{\mathbf3}$.

\subsection{Extremal-weight lookup}
\label{app:subsec:su3-extremal-lookup}

Let \(V_{(p,q)}\) be the irreducible \(SU(3)\) representation with
highest weight \(\Lambda=(p,q)\).  In the conventions of this appendix,
\(F_1,F_2,F_{12}\) are the positive-root operators and
\(E_1,E_2,E_{12}\) are their Hermitian conjugates and lower weights.
For an extremal vector \(f\) of weight \(w\Lambda\), the criterion is
\[
 w^{-1}\alpha>0\ \Longrightarrow\ F_\alpha f=0,
 \qquad
 w^{-1}\alpha<0\ \Longrightarrow\ E_\alpha f=0.
\]
Using
\[
 s_1(u,v)=(-u,u+v),
 \qquad
 s_2(u,v)=(u+v,-v),
\]
one obtains the following complete lookup table for the annihilation
patterns used in the main text:
\begin{equation}
\begin{array}{c|c|c}
\text{annihilation conditions}
 &\text{extremal weight }(u,v)&\text{Weyl element}\\ \hline
F_1f=E_2f=E_{12}f=0
 &(q,-p-q)&s_2s_1\\
F_2f=E_1f=E_{12}f=0
 &(-p-q,p)&s_1s_2\\
E_1f=F_2f=F_{12}f=0
 &(-p,p+q)&s_1\\
E_2f=F_1f=F_{12}f=0
 &(p+q,-q)&s_2\\
F_1f=F_2f=F_{12}f=0
 &(p,q)&1\\
E_1f=E_2f=E_{12}f=0
 &(-q,-p)&w_0\\ \hline
E_1f=E_2f=F_{12}f=0
 &\text{none unless }(p,q)=(0,0)&--\\
F_1f=F_2f=E_{12}f=0
 &\text{none unless }(p,q)=(0,0)&--
\end{array}
\label{app:eq:su3-extremal-lookup}
\end{equation}
The longest Weyl element is
\begin{equation}
 w_0=s_1s_2s_1=s_2s_1s_2,
 \qquad
 w_0(u,v)=(-v,-u),
 \qquad
 w_0^2=1.
\end{equation}
In particular, $w_0(p,q)=(-q,-p)$, as in the sixth row of
\eqref{app:eq:su3-extremal-lookup}.  The last two patterns are
impossible for a nontrivial extremal vector because the required signs
of \(w^{-1}\alpha_1,w^{-1}\alpha_2\) are incompatible with the sign
required for
\(w^{-1}(\alpha_1+\alpha_2)\).  In the trivial representation all root
operators vanish; when this case occurs in the main text, the remaining
coupled radial equations must still be analysed separately.

\section{The hyper-K\"ahler and complex structures on $T^*\CP^2$}
\label{tcp:app:hk}

This appendix collects two facts about $T^*\CP^2$ that use its
hyper-K\"ahler and complex structures rather than the separated
analysis of Section~\ref{tcp:sec:dirac-zero-modes}.  The first is the
proof that the negative-chirality kernel vanishes.  The second is the
description of the spinor components as twisted $(0,q)$-forms.

\subsection{The \texorpdfstring{${\rm Sp}(1)$}{Sp(1)} symmetry of the \texorpdfstring{$L^2$}{L2} kernel}
\label{tcp:subsec:sp1-kernel}

The three K\"ahler forms of a hyper-K\"ahler metric act on spinors by
Clifford multiplication, and these three operators generate an action
of $\mathfrak{sp}(1)\cong\mathfrak{su}(2)$.  The result of this
subsection is that every $L^2$ zero mode is a singlet under this
action.  This gives the vanishing of the negative-chirality kernel,
and the orthogonality of positive-chirality zero modes to the
parallel spinors, without separating variables.

\paragraph{Conventions.}
In this subsection $c(v)$ denotes Clifford multiplication by a tangent
vector or one-form, normalised by $c(v)^2=-|v|^2$; we identify vectors
and one-forms using the metric.  In terms of the Hermitian matrices of
Appendix~\ref{app:sec:clifford} one may take $c(e^A)=\im\Gamma^A$.  The
operator $D^{(n)}=\sum_A c(e^A)\nabla^{(n)}_{\mathcal E_A}$ is then $\im$
times the operator \eqref{tcp:one-form-twisted-Dirac}, so the kernels
are the same, and it is formally self-adjoint.  For a two-form
$\omega=\frac12\omega_{AB}e^A\wedge e^B$ we write
$\operatorname{cl}(\omega)=\frac12\omega_{AB}c(e^A)c(e^B)$.  Let
$I_1,I_2,I_3$ be the parallel complex structures of the hyper-K\"ahler
metric, with $I_1$ the complex structure of
Section~\ref{tcp:sec:kahler-form} and $I_1I_2=I_3$, and let
$\omega_I(x,y)=g(I_Ix,y)$ be the K\"ahler forms; thus $\omega_1=J_1$.
The forms $\omega_2,\omega_3$ are anti-invariant under $I_1$, i.e.\
$\omega_{2,3}(I_1x,I_1y)=-\omega_{2,3}(x,y)$.  We write
$\mathcal K_n=\ker_{L^2}D^{(n)}$, the space of $L^2$ zero modes of
either chirality.

\begin{theorem}\label{tcp:thm:sp1-invariance}
For every allowed twisting charge $n$, every $L^2$ zero mode of
$D^{(n)}$ is annihilated by $\operatorname{cl}(\omega_1)$,
$\operatorname{cl}(\omega_2)$ and $\operatorname{cl}(\omega_3)$.
Consequently
\begin{equation}\label{tcp:eq:sp1-consequences}
 \ker_{L^2}D_-^{(n)}=0,
 \qquad
 \Pi\Psi_+=0\quad\text{for every }\Psi_+\in\ker_{L^2}D_+^{(n)},
\end{equation}
where $\Pi$ is the orthogonal projection onto the parallel spinors.
\end{theorem}

The consequences \eqref{tcp:eq:sp1-consequences} follow from the first
statement by linear algebra at a point, which we collect first.

\begin{lemma}[Algebraic facts]\label{tcp:lem:sp1-algebra}
At every point:
\begin{enumerate}
\item $[\operatorname{cl}(\omega_I),c(v)]=2\,c(I_Iv)$ for every
  tangent vector $v$;
\item $[\operatorname{cl}(\omega_I),\operatorname{cl}(\omega_J)]
  =4\operatorname{cl}(\omega_K)$ for $(I,J,K)$ a cyclic permutation of
  $(1,2,3)$, so $\frac14\operatorname{cl}(\omega_I)$ satisfy the
  commutation relations of $\mathfrak{su}(2)$; and
  $\operatorname{cl}(\omega_I)$ commutes with $\operatorname{cl}(\alpha)$
  for every two-form $\alpha$ in $\mathfrak{sp}(2)$, i.e.\ with
  $\alpha(I_Jx,I_Jy)=\alpha(x,y)$ for $J=1,2,3$;
\item no non-zero negative-chirality spinor is annihilated by all three
  $\operatorname{cl}(\omega_I)$, while in positive chirality the common
  kernel is five-dimensional and is the orthogonal complement of the
  space $\mathcal P$ of parallel spinors
  \eqref{tcp:eq:three-parallel-spinors};
\item a two-form $\alpha$ with $\operatorname{cl}(\alpha)|_{\mathcal P}=0$
  lies in $\mathfrak{sp}(2)$, and hence satisfies
  $\alpha(I_Ix,I_Iy)=\alpha(x,y)$ for $I=1,2,3$.
\end{enumerate}
\end{lemma}

\begin{proof}
\emph{Item 1.}  Write $c_A=c(e^A)$, so that $c_Ac_B+c_Bc_A=-2\delta_{AB}$.
Moving $c(v)$ to the left through $c_Bc_C$ by means of this relation
gives
\[
 c_Bc_C\,c(v)-c(v)\,c_Bc_C=2v_Bc_C-2v_Cc_B .
\]
Contracting with $\frac12\omega_{BC}$ gives
$[\operatorname{cl}(\omega),c(v)]=2\,\omega_{BC}v_B\,c_C
=2\,c\bigl(\omega(v,\cdot)\bigr)$ for any two-form $\omega$.  For
$\omega=\omega_I$ one has $\omega_I(v,\cdot)=g(I_Iv,\cdot)$, which is
item~1.

\emph{Item 2.}  Item~1 says that the commutator with
$\operatorname{cl}(\omega)$ acts on vectors as $2A_\omega$, where
$A_\omega$ is the skew endomorphism with $\omega(x,y)=g(A_\omega x,y)$.
The map $\omega\mapsto\operatorname{cl}(\omega)$ identifies two-forms
with $\mathfrak{spin}(8)$, and the commutator action on vectors is the
isomorphism $\mathfrak{spin}(8)\to\mathfrak{so}(8)$.  Hence
$[\operatorname{cl}(\omega),\operatorname{cl}(\alpha)]
=\operatorname{cl}(\gamma)$ with $2A_\gamma=[2A_\omega,2A_\alpha]$, i.e.\
$A_\gamma=2[A_\omega,A_\alpha]$.  For $\omega=\omega_I$, $\alpha=\omega_J$
we have $A_\omega=I_I$, $A_\alpha=I_J$ and $[I_I,I_J]=2I_K$, so
$A_\gamma=4I_K$ and $\gamma=4\omega_K$.  If $\alpha\in\mathfrak{sp}(2)$,
then $A_\alpha$ commutes with all $I_J$, so $\gamma=0$.

\emph{Items 3 and 4.}  By item~2, $\mathfrak{sp}(2)\oplus\mathfrak{sp}(1)
\subset\mathfrak{spin}(8)$, with $\mathfrak{sp}(1)$ spanned by the
$\operatorname{cl}(\omega_I)$.  Under ${\rm Sp}(2)\times{\rm Sp}(1)$ the
complexified tangent space is $E\otimes H$, with $E=\C^4$ and
$H=\C^2$ the defining representations, and the spinor spaces decompose
as
\[
 S_+\cong\Lambda^2_0E\oplus S^2H,\qquad S_-\cong E\otimes H,
\]
of dimensions $5+3$ and $8$.  The common kernel of the
$\operatorname{cl}(\omega_I)$ is the space of $\mathfrak{sp}(1)$
singlets.  $S_-$ is a sum of doublets of $\mathfrak{sp}(1)$ and has no
singlets.  In $S_+$ the singlets form $\Lambda^2_0E$, while $S^2H$ is a
triplet of $\mathfrak{sp}(1)$ on which $\mathfrak{sp}(2)$, the holonomy
algebra, acts trivially; so $S^2H=\mathcal P$, which proves item~3.  For
item~4, $\Lambda^2\cong\mathfrak{so}(8)$ decomposes as
$\mathfrak{sp}(2)\oplus\mathfrak{sp}(1)\oplus(\Lambda^2_0E\otimes S^2H)$,
of dimensions $10+3+15$.  The $\mathfrak{sp}(1)$ summand acts on
$S^2H$ as the adjoint representation, and the last summand maps $S^2H$
injectively into $\Lambda^2_0E$; only $\mathfrak{sp}(2)$ annihilates
$S^2H$.  A skew endomorphism commuting with $I_1,I_2,I_3$ preserves the
three forms $g(I_I\cdot,\cdot)$, which is the stated invariance.
All four items can also be checked directly with the matrices of
Appendix~\ref{app:sec:clifford}: the two-forms $\alpha$ with
$\operatorname{cl}(\alpha)|_{\mathcal P}=0$ span a ten-dimensional
subalgebra, its centraliser is three-dimensional and contains $J_1$,
and the common kernel of the centraliser is $\mathcal P^\perp$ in $S_+$
and zero in $S_-$.
\end{proof}

\paragraph{Why more than linear algebra is needed.}
By item~3, Theorem~\ref{tcp:thm:sp1-invariance} amounts to showing that
every zero mode is an $\mathfrak{sp}(1)$ singlet at every point.  This
is an analytic statement, and two things have to be established.

First, the operators $\operatorname{cl}(\omega_I)$ are pointwise, and
they do not commute with $D^{(n)}$: by item~1 their commutators with
$D^{(n)}$ are the operators $D_I$ defined below.  So it is not clear
that they even map zero modes to zero modes.  We show that they do, by
showing that every zero mode of $D^{(n)}$ is also annihilated by
$D_1,D_2,D_3$ (Lemmas~\ref{tcp:lem:equal-squares}
and~\ref{tcp:lem:all-four-vanish}).  Then $\mathcal K_n$ carries a
representation of $\mathfrak{sp}(1)$.

Second, this representation need not be trivial; $S_-$ itself consists
of doublets.  Triviality comes from a global property of $T^*\CP^2$:
the forms $\omega_2$ and $\omega_3$ are exact, with a primitive that
grows only linearly.  This makes $\operatorname{cl}(\omega_2)$ and
$\operatorname{cl}(\omega_3)$ a sum of anticommutators of
$D^{(n)}$ and $D_1$ with multiplication operators
(Lemma~\ref{tcp:lem:exactness-identity}).  As in supersymmetric quantum
mechanics, where an operator of the form $\{Q,X\}$ has vanishing matrix
elements between states annihilated by $Q$, the matrix elements of
$\operatorname{cl}(\omega_2)$ and $\operatorname{cl}(\omega_3)$ between
zero modes vanish (Lemma~\ref{tcp:lem:matrix-elements}).  The linear
growth of the primitive is what allows the integration by parts.

\paragraph{Step 1: the kernel is $\mathfrak{sp}(1)$-invariant.}
For $I=1,2,3$ define
\begin{equation}\label{tcp:eq:quaternionic-Dirac}
 D_I:=\tfrac12\bigl[\operatorname{cl}(\omega_I),D^{(n)}\bigr]
 =\sum_A c(I_I\mathcal E_A)\,\nabla^{(n)}_{\mathcal E_A},
\end{equation}
where the equality uses item~1 and $\nabla\omega_I=0$.  Since
$c(I_Iv)^2=-|v|^2$, the map $v\mapsto c(I_Iv)$ is another Clifford
multiplication, and it is parallel because $I_I$ is.  So $D_I$ is the
Dirac operator built from it; in particular $D_I$ is formally
self-adjoint.

\begin{lemma}\label{tcp:lem:equal-squares}
$D_I^2=(D^{(n)})^2$ for $I=1,2,3$.
\end{lemma}

\begin{proof}
Both operators have a Weitzenb\"ock formula.  At a point choose an
orthonormal frame with vanishing covariant derivative there.  Then
\[
 D_I^2=\nabla_n^*\nabla_n
 +\tfrac12\sum_{A,B}c(I_I\mathcal E_A)c(I_I\mathcal E_B)\,
   R^{(n)}(\mathcal E_A,\mathcal E_B),
\]
where $R^{(n)}$ is the curvature of the twisted spinor connection, the
sum of the spin curvature and the twisting curvature $\mathcal F_n$.  In
the orthonormal frame $f_A=I_I\mathcal E_A$, for which
$\mathcal E_A=-I_If_A$, the curvature term becomes
$\frac12\sum c(f_A)c(f_B)R^{(n)}(I_If_A,I_If_B)$.  The Riemann tensor of
a K\"ahler metric satisfies $R(I_Ix,I_Iy)=R(x,y)$, and
$\mathcal F_n(I_Ix,I_Iy)=\mathcal F_n(x,y)$ by
\eqref{tcp:eq:curvature-kills-parallel-spinors} and item~4 of
Lemma~\ref{tcp:lem:sp1-algebra}.  So the curvature term equals
$\frac12\sum c(f_A)c(f_B)R^{(n)}(f_A,f_B)$, which is the curvature term
of $(D^{(n)})^2$ written in the frame $f_A$.
\end{proof}

\begin{lemma}\label{tcp:lem:all-four-vanish}
If $\psi\in\mathcal K_n$, then $D_1\psi=D_2\psi=D_3\psi=0$.
\end{lemma}

\begin{proof}
Formally this is $\|D_I\psi\|^2=\langle\psi,D_I^2\psi\rangle
=\langle\psi,(D^{(n)})^2\psi\rangle=0$; we insert cutoffs to justify the
integration by parts.  Let $\chi_R$ be the distance cutoffs of
Lemma~\ref{tcp:lem:parallel-constraints}, with $|d\chi_R|\leq C/R$.
For compactly supported spinors, Lemma~\ref{tcp:lem:equal-squares} and
self-adjointness give $\|D_Iu\|=\|D^{(n)}u\|$.  With $u=\chi_R\psi$,
$D^{(n)}(\chi_R\psi)=c(d\chi_R)\psi$, so
$\|D_I(\chi_R\psi)\|\leq CR^{-1}\|\psi\|$.  Since
$\chi_RD_I\psi=D_I(\chi_R\psi)-c(I_Id\chi_R)\psi$, we obtain
$\|\chi_RD_I\psi\|\leq2CR^{-1}\|\psi\|\to0$.
\end{proof}

\begin{corollary}\label{tcp:cor:kernel-sp1-invariant}
$\mathcal K_n$ is invariant under $\operatorname{cl}(\omega_1)$,
$\operatorname{cl}(\omega_2)$ and $\operatorname{cl}(\omega_3)$.
\end{corollary}

\begin{proof}
For $\psi\in\mathcal K_n$, the definition of $D_I$ gives
$D^{(n)}(\operatorname{cl}(\omega_I)\psi)
=\operatorname{cl}(\omega_I)D^{(n)}\psi-2D_I\psi=0$, and
$\operatorname{cl}(\omega_I)\psi$ is square integrable because
$\operatorname{cl}(\omega_I)$ is a bounded endomorphism.
\end{proof}

\paragraph{Step 2: the action is trivial.}
The key identity expresses $\operatorname{cl}(\omega_2)$ through
anticommutators with $D^{(n)}$ and $D_1$.

\begin{lemma}[An anticommutator identity]\label{tcp:lem:exactness-identity}
Let $\beta$ be a real one-form and $\beta^I:=\beta\circ I_I$.  Then, as
operators on spinors,
\begin{equation}\label{tcp:eq:exactness-identity}
 \bigl\{D^{(n)},c(\beta)\bigr\}+\bigl\{D_I,c(\beta^I)\bigr\}
 =2\operatorname{cl}\bigl(\pi^-_I\,d\beta\bigr),
 \qquad
 \pi^-_I\alpha:=\tfrac12\bigl(\alpha-\alpha(I_I\cdot,I_I\cdot)\bigr).
\end{equation}
In particular, if $d\beta$ is anti-invariant under $I_I$, the right-hand
side is $2\operatorname{cl}(d\beta)$.
\end{lemma}

\begin{proof}
By the Leibniz rule and $c(\mathcal E_A)c(\beta)=-c(\beta)c(\mathcal E_A)
-2\beta_A$,
\[
 \{D^{(n)},c(\beta)\}\psi=\sum_Ac(\mathcal E_A)c(\nabla_A\beta)\psi
 -2\nabla^{(n)}_{\beta}\psi ,
\]
and in the same way, using $c(I_I\mathcal E_A)c(\gamma)
=-c(\gamma)c(I_I\mathcal E_A)-2\gamma(I_I\mathcal E_A)$,
\[
 \{D_I,c(\gamma)\}\psi=\sum_Ac(I_I\mathcal E_A)c(\nabla_A\gamma)\psi
 -2\sum_A\gamma(I_I\mathcal E_A)\nabla^{(n)}_{\mathcal E_A}\psi .
\]
For $\gamma=\beta^I$ one has $\gamma(I_I\mathcal E_A)=\beta(I_I^2\mathcal
E_A)=-\beta_A$, so the two first-order terms cancel; this is why $D_I$
is included.  In the zeroth-order terms, the symmetric part of
$\nabla\beta$ gives $-\operatorname{div}\beta$ in the first and
$+\operatorname{div}\beta$ in the second, and these cancel.  The
antisymmetric part gives $\operatorname{cl}(d\beta)$ in the first and,
since $\nabla_A\beta^I=(\nabla_A\beta)\circ I_I$, it gives
$-\operatorname{cl}\bigl(d\beta(I_I\cdot,I_I\cdot)\bigr)$ in the second.
The sum is $2\operatorname{cl}(\pi^-_Id\beta)$.
\end{proof}

We apply this with $I=1$ and $d\beta=\omega_2$ or $\omega_3$, which are
anti-invariant under $I_1$.  For this we need primitives of $\omega_2$
and $\omega_3$, and for the integration by parts below, control of their
growth.

\begin{lemma}[Exactness with linear growth]\label{tcp:lem:linear-primitive}
There is a smooth complex one-form $\theta$ on $T^*\CP^2$ and a
constant $\kappa\neq0$ with $d\theta=\kappa(\omega_2+\im\omega_3)$ and
$|\theta(x)|\leq C(1+\operatorname{dist}(x,x_0))$.
\end{lemma}

\begin{proof}
In the notation of Section~\ref{tcp:subsec:metric}, write
$Z=(W_1,W_2,W_3)$ and $W=(W_4,W_5,W_6)$.  On $\C^6$ the
$I_1$-holomorphic symplectic form is a constant multiple of
$\sum_i dW_{i+3}\wedge dW_i=d\bigl(\sum_iW_{i+3}\,dW_i\bigr)$.  On the level
set \eqref{tcp:level-surface} the one-form $W\cdot dZ$ is invariant under
the quotienting circle and vanishes on its generator, since
$W\cdot(\im Z)=\im\,W\!\cdot\!Z=0$.  It is therefore basic, and descends
to a one-form $\theta$ whose exterior derivative is the descended
holomorphic symplectic form, a non-zero multiple of
$\omega_2+\im\omega_3$.  For a horizontal vector $v$ one has
$|\theta(v)|\leq|W|\,|v|=b\,|v|\leq r|v|$, and the quotient metric agrees
with the ambient one on horizontal vectors.  Finally, $r$ is comparable
to the geodesic distance at infinity.
\end{proof}

\begin{lemma}\label{tcp:lem:matrix-elements}
For all $\varphi,\psi\in\mathcal K_n$,
$\langle\varphi,\operatorname{cl}(\omega_2)\psi\rangle
=\langle\varphi,\operatorname{cl}(\omega_3)\psi\rangle=0$.
\end{lemma}

\begin{proof}
Let $\beta=\operatorname{Re}(\theta/\kappa)$, so that $d\beta=\omega_2$.
Applying \eqref{tcp:eq:exactness-identity} with $I=1$ to $\psi$, and using
$D^{(n)}\psi=D_1\psi=0$ (Lemma~\ref{tcp:lem:all-four-vanish}),
\[
 2\operatorname{cl}(\omega_2)\psi
 =D^{(n)}\bigl(c(\beta)\psi\bigr)+D_1\bigl(c(\beta^1)\psi\bigr).
\]
Formally, pairing with $\varphi$ and moving $D^{(n)}$ and $D_1$ onto
$\varphi$ gives zero, since $D^{(n)}\varphi=D_1\varphi=0$.  But
$c(\beta)\psi$ need not be square integrable, since $\beta$ grows, so
we pair with $\chi_R\varphi$ instead.  Then the integration by parts
produces only the derivative of the cutoff:
\[
 2\langle\chi_R\varphi,\operatorname{cl}(\omega_2)\psi\rangle
 =\bigl\langle c(d\chi_R)\varphi,c(\beta)\psi\bigr\rangle
 +\bigl\langle c(I_1d\chi_R)\varphi,c(\beta^1)\psi\bigr\rangle ,
\]
up to signs that play no role.  By Lemma~\ref{tcp:lem:linear-primitive},
$|d\chi_R|\,|\beta|\leq C'$ on the annulus $A_R$ where $d\chi_R\neq0$:
the cutoff gains a factor $R^{-1}$ and the primitive loses at most a
factor $R$.  So the right-hand side is bounded by
$2C'\|\varphi\|_{L^2(A_R)}\|\psi\|_{L^2(A_R)}$, which tends to zero as
$R\to\infty$, while the left-hand side tends to
$2\langle\varphi,\operatorname{cl}(\omega_2)\psi\rangle$.  The same
argument with $\beta=\operatorname{Im}(\theta/\kappa)$ gives the
statement for $\omega_3$.
\end{proof}

\begin{proof}[Proof of Theorem~\ref{tcp:thm:sp1-invariance}]
Let $\psi\in\mathcal K_n$.  By Corollary~\ref{tcp:cor:kernel-sp1-invariant},
$\varphi=\operatorname{cl}(\omega_2)\psi$ lies in $\mathcal K_n$, and
Lemma~\ref{tcp:lem:matrix-elements} gives
$\|\varphi\|^2=\langle\varphi,\operatorname{cl}(\omega_2)\psi\rangle=0$.
So $\operatorname{cl}(\omega_2)\psi=0$, and likewise
$\operatorname{cl}(\omega_3)\psi=0$.  By item~2 of
Lemma~\ref{tcp:lem:sp1-algebra},
$\operatorname{cl}(\omega_1)=\frac14[\operatorname{cl}(\omega_2),
\operatorname{cl}(\omega_3)]$, so $\operatorname{cl}(\omega_1)\psi=0$ as
well.  Thus $\psi$ is an $\mathfrak{sp}(1)$ singlet at every point, and
item~3 of Lemma~\ref{tcp:lem:sp1-algebra} gives
\eqref{tcp:eq:sp1-consequences}.
\end{proof}

\begin{remark}
The second statement in \eqref{tcp:eq:sp1-consequences} is the
constraint $z_1=\tilde z_1=0$, $z_2+\im\tilde z_2=0$ of
Lemma~\ref{tcp:lem:parallel-constraints}, obtained here together with
the vanishing of the negative-chirality kernel.  The argument uses
neither separation of variables nor an isotypic decomposition.  The only
inputs specific to $T^*\CP^2$ are the hyper-K\"ahler property, the fact
that the twisting curvature annihilates the parallel spinors, and
Lemma~\ref{tcp:lem:linear-primitive}.
\end{remark}

\subsection{Spinors as forms}
\label{tcp:subsec:dolbeault-component-dictionary}

On a Ricci-flat K\"ahler manifold of complex dimension four the spinor
bundle can be identified with $\Lambda^{0,\bullet}$, and the twisted Dirac
operator becomes $\sqrt2(\bar\partial_n+\bar\partial_n^{\,*})$.  For the
Calabi metrics on canonical bundles, and in particular for $K_{F_{1,2}}$,
the resulting dictionary between the spinor components and forms is
given in \cite[Section~3.7]{KrasnovCP1CP2}.  On $T^*\CP^2$ the
dictionary is different, and this is why we spell it out.  There are
two reasons.  First, the K\"ahler form \eqref{tcp:J1-orthonormal},
$J_1=e^{87}+e^{12}-e^{34}+e^{56}$, has the opposite sign in the
$(e^3,e^4)$ plane from the Calabi K\"ahler form
$\omega_M=e^{12}+e^{34}+e^{56}+e^{87}$, so the complex structure, and
with it the Clifford vacuum, is different.  Second, the directions
$e^3,e^4$ are vertical here (they collapse at the bolt together with
$e^7,e^8$), whereas for a canonical bundle they are horizontal.

For $J_1$ the unitary co-frame is
\begin{equation}
 \vartheta^0=e^8+\im e^7,\qquad
 \vartheta^1=e^1+\im e^2,\qquad
 \vartheta^2=e^3-\im e^4,\qquad
 \vartheta^3=e^5+\im e^6,
 \qquad
 J_1=\frac{\im}{2}\sum_{A=0}^3\vartheta^A\wedge\bar\vartheta^A .
 \label{tcp:dolbeault-unitary-coframe}
\end{equation}
The corresponding annihilation operators are proportional to
$\Gamma^8+\im\Gamma^7$, $\Gamma^1+\im\Gamma^2$, $\Gamma^3-\im\Gamma^4$ and
$\Gamma^5+\im\Gamma^6$.  Applied to the component vectors
\eqref{tcp:eq:spinor-parametrisation}, all four annihilate $z_1$, which
is therefore the vacuum, the constant $(0,0)$-form; each other component
is obtained from it by exterior multiplication with some of the
$\bar\vartheta^A$.  Writing
$\bar\vartheta^{A_1\cdots A_q}=\bar\vartheta^{A_1}\wedge\cdots\wedge
\bar\vartheta^{A_q}$, the dictionary is, up to constant phases of the basis
spinors,
\begin{equation}\label{tcp:positive-dolbeault-dictionary}
\begin{array}{c|cccc|cccc}
 S_+&z_1&z&z_2&z_3&\tz_1&\tz&\tz_2&\tz_3\\ \hline
 &1&\bar\vartheta^{23}&\bar\vartheta^{12}&\bar\vartheta^{13}&
 \bar\vartheta^{0123}&\bar\vartheta^{01}&\bar\vartheta^{03}&\bar\vartheta^{02}\\[2mm]
 S_-&w_1&w&w_2&w_3&\tw_1&\tw&\tw_2&\tw_3\\ \hline
 &\bar\vartheta^{0}&\bar\vartheta^{023}&\bar\vartheta^{012}&\bar\vartheta^{013}&
 \bar\vartheta^{123}&\bar\vartheta^{1}&\bar\vartheta^{3}&\bar\vartheta^{2}
\end{array}
\end{equation}
so that
\begin{equation}\label{tcp:spinors-as-dolbeault-forms}
 S_+\simeq\Lambda^{0,\mathrm{even}},\qquad
 S_-\simeq\Lambda^{0,\mathrm{odd}},
\end{equation}
the opposite of the parity found for canonical bundles in
\cite[Section~3.7]{KrasnovCP1CP2}.

The two dictionaries nevertheless agree on what matters for the zero
modes.  The one-forms $\mu,\nu$ measure the variation of the point of
the zero section (for $Z=a(1,0,0)g$ one has
$dZ=da\,(1,0,0)g+a(\im\alpha_1,\nu,\mu)g$), so the antiholomorphic
horizontal directions are $\bar\vartheta^1,\bar\vartheta^3$ and the
vertical ones $\bar\vartheta^0,\bar\vartheta^2$.  Thus $z_3$, which
carries all zero modes of positive charge, is the top horizontal form
$\bar\vartheta^{13}$, and $\tz_3$, which carries those of negative
charge, is the top vertical form $\bar\vartheta^{02}$.  On a canonical
bundle $z_3=\bar\vartheta^{123}$ and $\tz_3=\bar\vartheta^0$ are again the
top horizontal and top vertical forms.  In both cases, therefore, the
zero modes of positive charge are horizontal $(0,r)$-forms, where $r$
is the complex dimension of the zero section: $(0,2)$-forms on
$T^*\CP^2$ and $(0,3)$-forms on $K_{F_{1,2}}$.

\end{document}